\documentclass[11pt]{article}
\usepackage[margin=1in]{geometry}
\usepackage{amsmath,amssymb,amsthm}
\usepackage{enumitem}
\usepackage{booktabs,array}
\usepackage{graphicx}
\usepackage{xcolor}
\usepackage{tikz}
\usepackage{url}
\usepackage{newunicodechar}
\newunicodechar{∀}{\ensuremath{\forall}}
\newunicodechar{ℕ}{\ensuremath{\mathbb N}}
\newunicodechar{ℝ}{\ensuremath{\mathbb R}}
\newunicodechar{→}{\ensuremath{\to}}
\newunicodechar{≃}{\ensuremath{\simeq}}
\newunicodechar{σ}{\ensuremath{\sigma}}
\newunicodechar{κ}{\ensuremath{\kappa}}
\newunicodechar{α}{\ensuremath{\alpha}}
\usepackage[colorlinks=true,linkcolor=blue!50!black,urlcolor=blue!50!black,citecolor=blue!50!black]{hyperref}

\newtheorem{theorem}{Theorem}
\newtheorem{corollary}{Corollary}
\newtheorem{proposition}{Proposition}
\newtheorem{lemma}{Lemma}
\theoremstyle{remark}
\newtheorem*{remark}{Remark}

\newcommand{\E}{\mathbb{E}}
\renewcommand{\Pr}{\mathbb{P}}
\newcommand{\Var}{\mathrm{Var}}
\newcommand{\one}{\mathbf 1}
\newcommand{\Pc}{P_{\mathrm{coll}}}
\title{A central limit theorem for the number of distinct partial sums\\ of a random ordering of a finite abelian group}
\author{Andrei Brasoveanu\\[2pt]\small Independent researcher\\\small\href{mailto:abrasoveanu@protonmail.com}{\texttt{abrasoveanu@protonmail.com}}}
\date{}

\begin{document}
\maketitle

\begin{abstract}
Let $G$ be a finite abelian group of order $n$, let $(x_1,\dots,x_n)$ be a uniformly random ordering of its elements, and let $N$ be the number of distinct partial sums $x_1+\dots+x_k$, $1\le k\le n$. In earlier work we proved Lev's conjecture $\E(N)=(1-e^{-1})n+O(\log n)$ and showed $\mathrm{Var}(N)=(e^{-1}-2e^{-2})n+O(\log^2 n)$. Here we prove that $N$ is asymptotically normal: for any sequence of finite abelian groups whose orders tend to infinity, $(N-n(1-(1-1/n)^n))/\sqrt{n}$ converges in distribution to $\mathcal{N}(0,e^{-1}-2e^{-2})$. This answers the question left open in the earlier paper and extends Weiss's central limit theorem for the classical occupancy problem to sampling without replacement in a group. We also obtain a rate: the characteristic function of the normalized count is within $C_\varepsilon(1+|t|)^2n^{-1/2+\varepsilon}$ of the Gaussian one for every $\varepsilon>0$, which gives a Kolmogorov distance $O(n^{-1/6+\varepsilon})$. A central limit theorem also holds for the first $m\sim\alpha n$ partial sums, with limiting variance $e^{-\alpha}-(1+\alpha)e^{-2\alpha}$, and the finite-dimensional distributions of the centred and scaled process $\alpha\mapsto N_{\lfloor\alpha n\rfloor}$ converge to those of a Gaussian process. We write $N$ as the occupancy mean plus a martingale with bounded increments plus a predictable bias. The martingale is handled by a quantitative martingale central limit theorem on finite probability spaces. The bias is shown to be $n^{o(1)}$ in $L^2$ through an exact swap identity, which reduces the problem to comparing block-sum events before and after a single transposition. All theorems and corollaries are formally verified in Lean~4 with Mathlib (Section~\ref{sec:lean}).
\end{abstract}



\section{Introduction}

For a finite abelian group $G$ of order $n$ and a uniformly random ordering $(x_1,\dots,x_n)$ of its elements, let $S_k=x_1+\dots+x_k$ and let $N$ be the number of distinct values among $S_1,\dots,S_n$. Lev~\cite{Lev} conjectured that $\E(N)=(1-e^{-1}+o(1))n$, by analogy with the occupancy problem in which $n$ balls are thrown independently into $n$ urns. Lev's motivation was the sequence $n!$ modulo a prime $p$; in the same connection, Cobeli, V\^aj\^aitu and Zaharescu~\cite{CVZ} had earlier studied the analogous question for random sequences of residues modulo $p$. In~\cite{B} we proved Lev's conjecture in the form
\[
\E(N)=c(n)+O(\log n),\qquad c(n)=n\Bigl(1-\bigl(1-\tfrac1n\bigr)^n\Bigr),
\]
identified the second-order term, and showed that $\mathrm{Var}(N)=\sigma^2n+O(\log^2n)$ with
\[
\sigma^2=e^{-1}-2e^{-2},
\]
which is the occupancy variance up to $O(\log^2n)$. For the occupancy count, asymptotic normality goes back to Weiss~\cite{Weiss} and R\'enyi~\cite{Renyi} (see also~\cite{KSC}), and Englund~\cite{Englund} gave a remainder estimate. The count $N$ is the range of a walk whose steps are sampled without replacement; for transient random walks with independent steps, a central limit theorem for the range is due to Jain and Pruitt~\cite{JP,JP2}. The question of whether $N$ satisfies a central limit theorem was left open in~\cite{B}. We answer it.

\begin{theorem}\label{thm:clt}
Let $(G_j)$ be finite abelian groups with $n_j=|G_j|\to\infty$, and let $N^{(j)}$ be the number of distinct partial sums of a uniformly random ordering of $G_j$. Then
\[
\frac{N^{(j)}-c(n_j)}{\sqrt{n_j}}\ \Longrightarrow\ \mathcal N(0,\sigma^2),\qquad\sigma^2=e^{-1}-2e^{-2}.
\]
\end{theorem}

\begin{corollary}\label{cor:unif}
For every $\varepsilon>0$ there is $n_0$ such that for every finite abelian group $G$ of order $n\ge n_0$,
\[
\sup_{x\in\mathbb R}\Bigl|\Pr\Bigl(\frac{N-\E N}{\sqrt{\Var N}}\le x\Bigr)-\Phi(x)\Bigr|<\varepsilon,
\]
where $\Phi$ is the standard normal distribution function.
\end{corollary}

\begin{proof}
If not, there are $\varepsilon>0$ and groups $G_j$ with $|G_j|\to\infty$ for which the supremum is at least $\varepsilon$. By~\cite[Theorems~1 and~3]{B}, $(\E N-c(n))/\sqrt n\to0$ and $\Var N/n\to\sigma^2>0$, so by Theorem~\ref{thm:clt} and Slutsky's lemma $(N-\E N)/\sqrt{\Var N}\Rightarrow\mathcal N(0,1)$ along $(G_j)$. Since $\Phi$ is continuous, the convergence of distribution functions is uniform (P\'olya's theorem), a contradiction.
\end{proof}

The proof also gives a rate. Let $\varphi_n(t)=\E\exp\bigl(it(N-c(n))/\sqrt n\bigr)$ be the characteristic function of the normalized count.

\begin{theorem}\label{thm:rate}
For every $\varepsilon>0$ there is a constant $C_\varepsilon$ such that for every finite abelian group of order $n$ and every real $t$,
\[
\bigl|\varphi_n(t)-e^{-\sigma^2t^2/2}\bigr|\le C_\varepsilon(1+|t|)^2\,n^{-1/2+\varepsilon}.
\]
\end{theorem}

\begin{corollary}\label{cor:rate}
For every $0<a<\frac16$ there is a constant $C'_a$ such that for every finite abelian group of order $n\ge2$,
\[
\sup_{x\in\mathbb R}\Bigl|\Pr\Bigl(\frac{N-c(n)}{\sigma\sqrt n}\le x\Bigr)-\Phi(x)\Bigr|\le C'_a\,n^{-a},
\]
and the same bound, with a different constant, holds for $(N-\E N)/\sqrt{\Var N}$.
\end{corollary}

Corollary~\ref{cor:rate} follows from Theorem~\ref{thm:rate} by Esseen's smoothing inequality (Section~\ref{sec:rate}). For fixed $t$ the exponent in Theorem~\ref{thm:rate} is, up to $\varepsilon$, the classical one. The loss to $\frac16$ in the corollary comes from the factor $(1+|t|)^2$. The exponent $\frac16$ is also what the general martingale bounds of Bolthausen~\cite{Bolthausen} and Mourrat~\cite{Mourrat} give when they are combined with our estimates. For the occupancy count the Kolmogorov distance has order $n^{-1/2}$~\cite{Englund}, and the numerics of Section~\ref{sec:num} suggest the same here. The main step is that the bias $B$ described below satisfies $\E B^2=n^{o(1)}$ (Lemma~\ref{lem:keyrate}).

\paragraph{The first $m$ steps and the process.} For $0\le m\le n$ let $N_m$ be the number of distinct values among $S_1,\dots,S_m$, and let $c_m=n(1-q^m)$ with $q=1-\frac1n$, the mean number of occupied urns after $m$ balls.

\begin{theorem}\label{thm:prefix}
Let $n_j=|G_j|\to\infty$ and let $m_j\le n_j$ with $m_j/n_j\to\alpha\in(0,1]$. Then
\[
\frac{N^{(j)}_{m_j}-c_{m_j}}{\sqrt{n_j}}\ \Longrightarrow\ \mathcal N(0,\sigma_\alpha^2),\qquad\sigma_\alpha^2=e^{-\alpha}-(1+\alpha)e^{-2\alpha}.
\]
\end{theorem}

\begin{theorem}\label{thm:joint}
Let $n_j=|G_j|\to\infty$, let $\alpha_1,\dots,\alpha_d\in(0,1]$, and let $m_{i,j}\le n_j$ with $m_{i,j}/n_j\to\alpha_i$. Then the vector $\bigl((N^{(j)}_{m_{i,j}}-c_{m_{i,j}})/\sqrt{n_j}\bigr)_{i\le d}$ converges in distribution to the centred Gaussian vector with covariance matrix $(K(\alpha_i,\alpha_{i'}))_{i,i'}$, where
\[
K(\alpha,\beta)=e^{-\alpha-\beta}\bigl(e^{\alpha\wedge\beta}-1-\alpha\wedge\beta\bigr).
\]
\end{theorem}

For $\alpha=1$ Theorem~\ref{thm:prefix} is Theorem~\ref{thm:clt}, and $K(\alpha,\alpha)=\sigma_\alpha^2$ is the occupancy variance of Weiss and R\'enyi for $\alpha n$ balls in $n$ urns. Section~\ref{sec:prefix} proves both theorems, together with the mean and the variance of $N_m$ to the precision of~\cite{B} (Proposition~\ref{prop:prefixmv}).

Theorems~\ref{thm:clt}--\ref{thm:joint} and Corollaries~\ref{cor:unif} and~\ref{cor:rate} are formally verified in Lean, together with every lemma and proposition below, including the smoothing inequality used for Corollary~\ref{cor:rate} (Section~\ref{sec:lean}).

\paragraph{Method.} The partial sums form a random walk whose steps are sampled without replacement, so the indicators ``$S_k$ is new'' depend on one another in ways that independent occupancy does not see. In particular, a block $\{x,y\}$ can sum to $0$ only if $y=-x\ne x$, which is the source of the group dependence of $\E N$ seen in the simulations of~\cite{BMR} and explained in~\cite{B}. The same random model was studied by Berend and Mamana~\cite{BM}, for the differences and sums of consecutive elements. At the other extreme, orderings with $N=n$ are sequencings of $G$; by Gordon's theorem~\cite{Gordon}, a finite abelian group of order $n>1$ has one if and only if its Sylow $2$-subgroup is nontrivial and cyclic. The proof has three parts.
\begin{enumerate}[label=(\roman*)]
\item \emph{Decomposition} (Section~\ref{sec:dec}). We write $N-c(n)=M+B$, where $M$ is a martingale with increments bounded by $1$ and $B$ is a predictable bias that vanishes identically for the occupancy model.
\item \emph{The martingale part} (Sections~\ref{sec:mclt}--\ref{sec:M}). A short quantitative martingale central limit theorem on finite probability spaces (Proposition~\ref{prop:mclt}) shows $M/\sqrt n\Rightarrow\mathcal N(0,\sigma^2)$, once the conditional variance is shown to concentrate. This needs only first-order estimates: ``ghost'' points $S_{k-1}+x_J$, $J\ge k$, avoid the visited set at the occupancy rate (Lemma~\ref{lem:ghost}).
\item \emph{The bias} (Sections~\ref{sec:red}--\ref{sec:main}). The individual terms of $B$ have size about $n^{-1/2}$, so a termwise bound gives nothing. Instead, an exact identity reduces $\E B^2=o(n)$ to the covariance estimate $\E[NM]-\E[M^2]=o(n)$. A swap identity (Lemma~\ref{lem:theta}) rewrites this covariance through the effect of single transpositions of positions. Expanding by Bonferroni inequalities, every configuration cancels exactly or up to a negligible error, except one class $\mathcal O$, in which the rank of a system of block-sum equations drops by one. Summing over $\mathcal O$ exactly reproduces the occupancy value, which cancels the conditional variance term.
\end{enumerate}
The estimates on block sums come from~\cite{B}: the bound for joint character sums over disjoint random blocks, and conditioning on small blocks.

\paragraph{Conventions.} $\E$ and $\Pr$ refer to the uniform measure on the $n!$ orderings of $G$. Results of~\cite{B} are cited as~\cite[Theorem~$i$]{B} and~\cite[Lemma~$i$]{B}. Constants are explicit, except that some estimates are stated for all sufficiently large $n$ (Lemmas~\ref{lem:quadrate}(b) and~\ref{lem:keyrate}, and hence the constant of Theorem~\ref{thm:rate}); there the threshold is not computed. In Sections~\ref{sec:config} and~\ref{sec:main}, $C$ denotes an absolute constant; Appendix~\ref{app:config} gives the values proved there, which are those of the formal proof.

\section{The decomposition}\label{sec:dec}

Let $q=1-\frac1n$ and $w_k=q^{n-k}\in(0,1]$. Let $V_k=\{S_1,\dots,S_k\}$ (so $V_0=\emptyset$), $N_k=|V_k|$, $U_k=n-N_k$ and $Z=U_n=n-N$, the number of elements of $G$ that are never hit. Let $\xi_k=\one[S_k\notin V_{k-1}]$, so that $N=\sum_k\xi_k$. For $1\le k\le n$ put $r=r_k=n-k+1$ and, for $J\ge k$, let
\[
g_J=\one[S_{k-1}+x_J\notin V_{k-1}],\qquad\pi_k=\frac1{r}\sum_{J=k}^{n}g_J .
\]
We call $S_{k-1}+x_J$ a \emph{ghost}: it is the position the walk would reach at time $k$ if $x_J$ were taken next. Let $\tau_{kJ}$ be the transposition of positions $k$ and $J$, acting on orderings, and write $F\circ\tau_{kJ}$ for a function $F$ evaluated on the transposed ordering. Then $g_J=\xi_k\circ\tau_{kJ}$, and $\pi_k=\Pr(\xi_k=1\mid x_1,\dots,x_{k-1})$. Finally let $\iota_k=\xi_k-\pi_k$,
\[
M=\sum_{k=1}^nw_k\iota_k,\qquad B=\sum_{k=1}^nw_k\Bigl(\pi_k-\frac{U_{k-1}}n\Bigr),\qquad V=\sum_{k=1}^nw_k^2\,\pi_k(1-\pi_k).
\]

\begin{lemma}\label{lem:dec}
For every ordering, $N-c(n)=M+B$.
\end{lemma}

\begin{proof}
Put $\Psi_k=n-U_kq^{n-k}$. Then $\Psi_n=N$ and $\Psi_0=c(n)$. Since $U_k=U_{k-1}-\xi_k$,
\[
\Psi_k-\Psi_{k-1}=q^{n-k}\bigl(qU_{k-1}-U_{k-1}+\xi_k\bigr)=w_k\Bigl(\xi_k-\frac{U_{k-1}}n\Bigr)=w_k\iota_k+w_k\Bigl(\pi_k-\frac{U_{k-1}}n\Bigr).
\]
Summing over $k$ proves the lemma.
\end{proof}

In the occupancy model (independent uniform $S_k$) one has $\pi_k=U_{k-1}/n$, so $B=0$, and Lemma~\ref{lem:dec} is the martingale route to the occupancy central limit theorem.

\begin{lemma}\label{lem:mart}
\begin{enumerate}[label=(\alph*),nosep]
\item If $F$ is invariant under every transposition of two positions $\ge k$ (for instance, if $F$ depends only on $x_1,\dots,x_{k-1}$), then $\E[F\iota_k]=0$.
\item $\E M=0$, $\E[\iota_k\iota_l]=0$ for $k\ne l$, $\E\iota_k^2=\E[\pi_k(1-\pi_k)]$, and $\E M^2=\E V$.
\item For every function $X$ of the ordering, $\E[\pi_kX]=\frac1r\sum_{J=k}^n\E[(\xi_k\circ\tau_{kJ})\,X]$.
\end{enumerate}
\end{lemma}

\begin{proof}
(c) is the definition of $\pi_k$ together with $g_J=\xi_k\circ\tau_{kJ}$. For (a), apply (c) with $X=F$: since $\tau_{kJ}$ is a measure-preserving involution and $F\circ\tau_{kJ}=F$, we get $\E[(\xi_k\circ\tau_{kJ})F]=\E[\xi_kF]$ for each $J$, so $\E[\pi_kF]=\E[\xi_kF]$. Both $\pi_l$ and $\xi_l$ with $l<k$ are invariant under transpositions of positions $\ge k$, and so is $\pi_k$, because such a transposition permutes the ghosts. Hence (a) gives the orthogonality in (b) and $\E[\xi_k\pi_k]=\E\pi_k^2$, so $\E\iota_k^2=\E\xi_k-2\E\pi_k^2+\E\pi_k^2=\E[\pi_k(1-\pi_k)]$.
\end{proof}

\section{A martingale central limit theorem on finite probability spaces}\label{sec:mclt}

The following is McLeish's product argument~\cite{McLeish} in quantitative form; for the general theory see~\cite{HH}. It is formalized as a standalone module that does not depend on the rest of the development.

\begin{proposition}\label{prop:mclt}
Let $\Omega$ be a finite set with the uniform measure and let $X_1,\dots,X_K:\Omega\to\mathbb R$ satisfy the martingale condition $\E[\varphi(X_1,\dots,X_{k-1})X_k]=0$ for all $k$ and all $\varphi:\mathbb R^{k-1}\to\mathbb C$. Suppose $|X_k|\le c$ and $Q=\sum_kX_k^2\le C$ pointwise, and let $\sigma^2\ge0$. Then, with $S=\sum_kX_k$, for every $t\in\mathbb R$,
\[
\bigl|\E e^{itS}-e^{-t^2\sigma^2/2}\bigr|\le2|t|^3cC+e^{t^2C/2}\,\frac{t^2}2\,\E|Q-\sigma^2| .
\]
Consequently, if arrays $(X^{(m)}_k)$ satisfy these hypotheses with $c_m\to0$, a fixed $C$ and $\E|Q_m-\sigma^2|\to0$, then $S_m\Rightarrow\mathcal N(0,\sigma^2)$.
\end{proposition}

\begin{proof}
Let $T=\prod_k(1+itX_k)$. The difference between the products over $k\le l$ and over $k\le l-1$ is $itX_l\prod_{k<l}(1+itX_k)$, which has mean $0$ by the martingale condition, so $\E T=1$. For real $x$ one has $|e^{ix}-(1+ix)e^{-x^2/2}|\le2|x|^3$, and both $e^{ix}$ and $(1+ix)e^{-x^2/2}$ have modulus at most $1$, because $|1+ix|\le e^{x^2/2}$. Telescoping the two products,
\[
\bigl|e^{itS}-Te^{-t^2Q/2}\bigr|\le\sum_k2|tX_k|^3\le2|t|^3cQ\le2|t|^3cC .
\]
Since $\E T=1$, we have $\E[Te^{-t^2Q/2}]-e^{-t^2\sigma^2/2}=\E\bigl[T\bigl(e^{-t^2Q/2}-e^{-t^2\sigma^2/2}\bigr)\bigr]$. Here $|T|\le e^{t^2Q/2}\le e^{t^2C/2}$, and $|e^{-a}-e^{-b}|\le|a-b|$ for $a,b\ge0$. This proves the bound. The last statement follows from L\'evy's continuity theorem.
\end{proof}

\begin{remark}
Proposition~\ref{prop:mclt} is formalized as a standalone Lean library, \texttt{MartingaleCLT}, which depends only on Mathlib and not on the rest of this work. It applies to any finite probability space with the uniform measure and any array satisfying the martingale condition, so it covers statistics of uniformly random permutations, subsets, words or graphs that can be written as sums of bounded martingale differences, for instance via a Doob martingale. Proposition~\ref{prop:mclt} gives an explicit bound on characteristic functions, not only a limit. At the version pinned here, Mathlib contains the central limit theorem for independent, identically distributed variables but, to our knowledge, no martingale version. We intend to offer the library for inclusion in Mathlib.
\end{remark}

\section{Block sums, ghost avoidance and the martingale part}\label{sec:M}

\paragraph{Block sums.} A \emph{labeling} is a partition of the positions $\{1,\dots,n\}$ into a \emph{free class} $A_0$ and \emph{atoms} $A_1,\dots,A_a$. Given an ordering, put $y_l=\sum_{i\in A_l}x_i$ and $y=(y_1,\dots,y_a)\in G^a$. For a set $S\subseteq\{1,\dots,a\}$ of \emph{small} atoms and $H\subseteq G^a$, let
\[
\mathcal E_S(H)=\E\,\#\{z\in H:\ z_l=y_l\text{ for all }l\in S\}.
\]

\begin{lemma}\label{lem:block}
\begin{enumerate}[label=(\alph*),nosep]
\item Let $L\ge1$. Suppose $|A_0|\ge L$, $|A_l|\ge L$ for $l\notin S$, and $4\sum_{l\in S}|A_l|\le n$. Then for every $H\subseteq G^a$,
\[
\Bigl|\Pr(y\in H)-\frac{\mathcal E_S(H)}{n^{a-|S|}}\Bigr|\le\mathcal E_S(H)\,(n+1)^{a+1}e^{-L/4}.
\]
In particular, if all classes have at least $L$ elements, $\Pr(y\in H)=|H|n^{-a}\pm|H|(n+1)^{a+1}e^{-L/4}$.
\item Suppose all classes are nonempty, $L'\ge6(a+1)\log(n+1)$ and $4(a+1)(L'+1)\le n$. Then $\Pr(y\in H)\le2^{a+1}|H|\,n^{-a}$.
\end{enumerate}
\end{lemma}

\begin{proof}
(a) Condition on the elements in the small atoms. Their sums have the law used in $\mathcal E_S$, and the remaining classes form a uniformly random ordered partition of the complement $W$ of their union, with $|G\setminus W|\le n/4$ and every class of size at least $L$. By the character expansion and~\cite[Lemma~1]{B}, applied with $m=|W|$ and $s=|G\setminus W|\le n/4$, so that $(m-s)/(2m)\ge\frac13$, every target vector for the large atoms has probability $n^{-(a-|S|)}$ up to $(n+1)^{a+1}e^{-L/4}$. Sum over the $z\in H$ that agree with the conditioned values. (b) This is the conditioning argument of~\cite[Lemma~3]{B} with arbitrary targets: each small class costs a factor at most $2/n$, and~\cite[Lemma~2]{B} bounds the large classes.
\end{proof}

\paragraph{Ghost avoidance.} For integers $R\ge0$ and $D\ge1$ let $L_R=\lceil4(2R+5)\log(n+1)\rceil+2$,
\[
c_1(R,D)=\frac{2^D(2D)^{R+1}+D^{R+1}}{(R+1)!},\qquad c_2(R,D)=\sum_{s=1}^{R}\frac{s\,2^{D+1}(2D)^s}{(s-1)!}+(R+2)^2(D+1)^{R+1}2^{R+1+D},
\]
and $e_D=e_D(R,n)=c_1(R,D)+c_2(R,D)(L_R+1)/n+2D/n$. Note that $c_1(R,D)\to0$ as $R\to\infty$ for fixed $D$.

\begin{lemma}\label{lem:ghost}
Let $2\le k\le n$ and let $J_1,\dots,J_D\in[k,n]$ be distinct. If $L_R+D+k-1\le n$ and $4(R+1+D)L_R\le n$, then
\[
\Bigl|\Pr\bigl(S_{k-1}+x_{J_d}\notin V_{k-1}\text{ for all }d\bigr)-\bigl(1-\tfrac Dn\bigr)^{k-1}\Bigr|\le e_D(R,n).
\]
\end{lemma}

\begin{proof}
The point $S_{k-1}$ itself is hit by a ghost only if some $x_{J_d}=0$, which has probability at most $D/n$; this accounts for the replacement of the exponent $k-2$ by $k-1$ at a cost of $2D/n$. The $D$ ghosts are distinct, so each earlier time $t\le k-2$ hits at most one of them. Let $h$ be the number of hits at times $t\le k-2$. By the truncated Bonferroni inequality $|\one[h=0]-\sum_{a\le R}(-1)^a\binom ha|\le\binom h{R+1}$, and $\binom ha$ is the number of \emph{configurations}: $a$-sets $A$ of times together with an assignment $f:A\to\{1,\dots,D\}$, such that $S_t=S_{k-1}+x_{J_{f(t)}}$ for $t\in A$. Such an event is a system of block-sum equations for the labeling whose atoms are the blocks between consecutive times of $A\cup\{k-1\}$, with the positions $J_d$ split off. If all these blocks and the free class have at least $L_R$ elements, Lemma~\ref{lem:block}(a) gives probability $n^{-a}$ up to $(n+1)^{a+1}e^{-L_R/4}$; otherwise conditioning on the small blocks, as in Lemma~\ref{lem:block}(b), gives at most $2^{a+D}n^{-a}$ plus the same error. The main terms sum to $\sum_{a\le R}(-1)^a\binom{k-2}aD^an^{-a}$, the truncation of $(1-D/n)^{k-2}$. Configurations with a small block number at most $aL_R\binom n{a-1}D^a$ for each $a$, which gives the $c_2$ term. The Bonferroni remainder and the tail of the binomial series give $c_1$.
\end{proof}

\begin{lemma}\label{lem:moments}
Let $2\le k\le n$, $r=n-k+1$, $p_1=q^{k-1}$ and $p_2=(1-\frac2n)^{k-1}$. If $L_R+k+1\le n$ and $4(R+3)L_R\le n$, then, with $e_D=e_D(R,n)$,
\[
|\E\pi_k-p_1|\le e_1,\qquad\Bigl|\E\pi_k^2-\frac{p_1}r-\Bigl(1-\frac1r\Bigr)p_2\Bigr|\le e_1+e_2,\qquad\E(\pi_k-p_1)^2\le\frac1r+3e_1+e_2 .
\]
\end{lemma}

\begin{proof}
Expand $\pi_k$ and $\pi_k^2=r^{-2}\bigl(\sum_Jg_J+\sum_{J\ne J'}g_Jg_{J'}\bigr)$, and apply Lemma~\ref{lem:ghost} with $D=1$ and $D=2$. The last bound follows from the first two and $p_2\le p_1^2$.
\end{proof}

\begin{proposition}\label{prop:M}
\begin{enumerate}[label=(\alph*),nosep]
\item $\E\,|V/n-\sigma^2|\to0$ as $n\to\infty$, uniformly over finite abelian groups of order $n$.
\item Under the hypotheses of Theorem~\ref{thm:clt}, $M/\sqrt n\Rightarrow\mathcal N(0,\sigma^2)$.
\end{enumerate}
\end{proposition}

\begin{proof}
Let $\sigma_n^2=\frac1n\sum_kw_k^2q^{k-1}(1-q^{k-1})$. This is a Riemann sum for $\int_0^1e^{-2(1-s)}e^{-s}(1-e^{-s})\,ds=e^{-2}\int_0^1(e^s-1)\,ds=\sigma^2$, so $\sigma_n^2\to\sigma^2$. Since $|\pi(1-\pi)-p(1-p)|\le|\pi-p|$ for $\pi,p\in[0,1]$, we have $|V/n-\sigma_n^2|\le\frac1n\sum_k|\pi_k-q^{k-1}|$. For the $k$ with $L_R+k+1\le n$ we have $r\ge L_R$, so Lemma~\ref{lem:moments} and the Cauchy--Schwarz inequality give $\E|\pi_k-q^{k-1}|\le(1/L_R+3e_1+e_2)^{1/2}$. At most $L_R+3$ values of $k$ remain, and each contributes at most $1/n$. Hence
\[
\E\Bigl|\frac Vn-\sigma_n^2\Bigr|\le\frac{L_R+3}n+\Bigl(\frac1{L_R}+3e_1+e_2\Bigr)^{1/2}.
\]
Given $\varepsilon>0$, choose $R$ with $3c_1(R,1)+c_1(R,2)$ small, and then $n$ large. This proves (a).

For (b), let $X_k=w_k\iota_k/\sqrt n$. Then $S=\sum_kX_k=M/\sqrt n$, the martingale condition holds by Lemma~\ref{lem:mart}(a), $|X_k|\le n^{-1/2}$, and $Q=\sum_kX_k^2\le1$. Since $\xi_k^2=\xi_k$, we have $\iota_k^2-\pi_k(1-\pi_k)=\iota_k(1-2\pi_k)$. These are martingale differences bounded by $1$, so they are orthogonal by Lemma~\ref{lem:mart}(a), and
\[
\E\Bigl(Q-\frac Vn\Bigr)^2=\frac1{n^2}\sum_kw_k^4\,\E\bigl[\iota_k^2(1-2\pi_k)^2\bigr]\le\frac1n .
\]
Together with (a), this gives $\E|Q-\sigma^2|\to0$, and Proposition~\ref{prop:mclt} applies with $c=n^{-1/2}$ and $C=1$.
\end{proof}

\section{Reduction to a covariance estimate}\label{sec:red}

\begin{lemma}\label{lem:EB2}
Let $\Delta=\E[NM]-\E[M^2]=\sum_kw_k\bigl(\E[N\iota_k]-w_k\E[\pi_k(1-\pi_k)]\bigr)$. Then
\[
\E B^2=\Var N-\E V+(\E N-c(n))^2-2\Delta .
\]
\end{lemma}

\begin{proof}
By Lemma~\ref{lem:dec}, $B=(N-c(n))-M$. Expand the square and use $\E M=0$ and $\E M^2=\E V$ (Lemma~\ref{lem:mart}).
\end{proof}

\begin{proposition}\label{prop:key}
$\Delta=o(n)$, uniformly over finite abelian groups of order $n$.
\end{proposition}

Sections~\ref{sec:theta}--\ref{sec:main} prove Proposition~\ref{prop:key}.

\begin{proof}[Proof of Theorem~\ref{thm:clt}]
By Lemma~\ref{lem:EB2}, $\E B^2/n\to0$ uniformly. Indeed, $\Var N/n\to\sigma^2$ by~\cite[Theorem~3]{B}, $\E V/n\to\sigma^2$ by Proposition~\ref{prop:M}(a), $(\E N-c(n))^2/n=O(\log^2n/n)$ by~\cite[Theorem~1]{B}, and $\Delta/n\to0$ by Proposition~\ref{prop:key}. Since $|e^{ia}-e^{ib}|\le|a-b|$,
\[
\Bigl|\E e^{it(N-c(n))/\sqrt n}-\E e^{itM/\sqrt n}\Bigr|\le|t|\,\frac{\E|B|}{\sqrt n}\le|t|\Bigl(\frac{\E B^2}n\Bigr)^{1/2}\to0,
\]
and Proposition~\ref{prop:M}(b) and L\'evy's continuity theorem finish the proof.
\end{proof}

\section{Single transpositions}\label{sec:theta}

Let $p_1=p_1(k)=q^{k-1}$, $p_2=p_2(k)=(1-\frac2n)^{k-1}$, $r=n-k+1$ as before, and
\[
\Theta_k=\E[Z\iota_k]+w_k\,\E[\pi_k(1-\pi_k)],\qquad\Gamma_J=\Gamma_J^{(k)}=\E\bigl[\xi_k\,(Z-Z\circ\tau_{kJ})\bigr]\quad(J>k).
\]
In the occupancy model $Z\approx U_kq^{n-k}$, and $\Theta_k\approx0$ expresses the occupancy cancellation.

\begin{lemma}\label{lem:theta}
\begin{enumerate}[label=(\alph*),nosep]
\item $\Delta=-\sum_kw_k\Theta_k$, hence $|\Delta|\le\sum_k|\Theta_k|$.
\item (Swap identity.) $\E[Z\iota_k]=\frac1r\sum_{J=k+1}^n\Gamma_J$.
\item $|\Gamma_J|\le J-k$.
\item $|\Theta_k|\le r+1$ and $|\Theta_k|\le2n(k-1)/r+1$.
\end{enumerate}
\end{lemma}

\begin{proof}
(a) $N=n-Z$ and $\E\iota_k=0$. (b) By Lemma~\ref{lem:mart}(c) with $X=Z$, and since $\tau_{kJ}$ is a measure-preserving involution, $\E[\pi_kZ]=\frac1r\sum_{J\ge k}\E[\xi_k\,Z\circ\tau_{kJ}]$. Subtract this from $\E[\xi_kZ]=\frac1r\sum_{J\ge k}\E[\xi_kZ]$; the term $J=k$ vanishes. (c) The transposition $\tau_{kJ}$ adds $\delta=x_J-x_k$ to $S_k,\dots,S_{J-1}$ and fixes all other partial sums, so $Z$ changes by at most $J-k$. (d) $N_{k-1}$ is a function of $x_1,\dots,x_{k-1}$, so $\E[N\iota_k]=\E[(N-N_{k-1})\iota_k]$ by Lemma~\ref{lem:mart}(a), and $0\le N-N_{k-1}\le r$, $|\iota_k|\le1$. For the second bound, at most $k-1$ of the $r$ distinct ghosts lie in $V_{k-1}$, so $1-\pi_k\le(k-1)/r$. Also $|\xi_k-\pi_k|\le(1-\xi_k)+(1-\pi_k)$ and $\E\xi_k=\E\pi_k$, so $\E|\iota_k|\le2(k-1)/r$ and $|\E[Z\iota_k]|\le2n(k-1)/r$. Finally $0\le w_k\pi_k(1-\pi_k)\le1$.
\end{proof}

So everything rests on $\Gamma_J$, which compares the configurations of the walk before and after a single transposition. The next section shows that, for $k$ and $J$ not too close to each other or to the ends, $\Gamma_J\approx-w_k(p_1-p_2)$, while $\E[\pi_k(1-\pi_k)]\approx(1-\frac1r)(p_1-p_2)$ by Lemma~\ref{lem:moments}. By Lemma~\ref{lem:theta}(b) the two contributions to $\Theta_k$ cancel.

\section{Configuration expansion of \texorpdfstring{$\Gamma_J$}{Gamma\_J}}\label{sec:config}

Fix $2\le k<J\le n$ and write $\tau=\tau_{kJ}$ and $\mathcal W=\{k,\dots,J-1\}$, the window of times whose partial sums $\tau$ moves.

\paragraph{Bonferroni.} For orderings $\rho_1,\rho_2$ let $h_1$ be the number of times $t\le k-1$ with $S_t(\rho_1)=S_k(\rho_1)$, and $h_2(g)$ the number of times $t\le n$ with $S_t(\rho_2)=g$. Then $\xi_k(\rho_1)Z(\rho_2)=\sum_{g\in G}\one[h_1+h_2(g)=0]$. Expanding $\binom{h_1+h_2(g)}a$ by Vandermonde's identity and summing over $g$, we obtain configuration weights indexed by pairs $(A_1,A_2)$ with $A_1\subseteq[1,k-1]$ and $A_2\subseteq[1,n]$:
\[
W_{\rho_1,\rho_2}(A_1,A_2)=\one\bigl[S_s(\rho_1)=S_k(\rho_1)\ \forall s\in A_1\bigr]\cdot\begin{cases}n,&A_2=\emptyset,\\ \one\bigl[S(\rho_2)\text{ is constant on }A_2\bigr],&A_2\ne\emptyset.\end{cases}
\]
Let $C_a(\rho_1,\rho_2)=\sum_{|A_1|+|A_2|=a}W_{\rho_1,\rho_2}(A_1,A_2)$. Say that $A_2$ \emph{straddles} the window if it meets both $\mathcal W$ and its complement.

\begin{lemma}\label{lem:expand}
Pointwise, $\bigl|\xi_k(\rho_1)Z(\rho_2)-\sum_{a\le R}(-1)^aC_a(\rho_1,\rho_2)\bigr|\le C_{R+1}(\rho_1,\rho_2)$. Consequently
\[
\Bigl|\Gamma_J-\sum_{a\le R}(-1)^a\sum_{\substack{|A_1|+|A_2|=a\\A_2\text{ straddles }\mathcal W}}\E\bigl[W_{\omega,\omega}(A_1,A_2)-W_{\omega,\tau\omega}(A_1,A_2)\bigr]\Bigr|\le\E\bigl[C_{R+1}(\omega,\omega)+C_{R+1}(\omega,\tau\omega)\bigr],
\]
where $\omega$ denotes the uniformly random ordering.
\end{lemma}

\begin{proof}
The first statement is the truncated Bonferroni inequality applied to $h_1+h_2(g)$, summed over $g$. For the second, if $A_2$ does not straddle $\mathcal W$, then $\tau$ shifts either all or none of the partial sums indexed by $A_2$, so the constancy on $A_2$ is unchanged and the two weights agree pointwise. This includes $A_2=\emptyset$.
\end{proof}

\paragraph{Event form.} For straddling $A_2$, apply $\tau$ to the second term. Since $S_s(\tau\omega)=S_s(\omega)$ for $s<k$ and $S_k(\tau\omega)=S_{k-1}+x_J$, we get
\[
\E\bigl[W_{\omega,\omega}-W_{\omega,\tau\omega}\bigr]=\Pr(E_1)-\Pr(E_2),
\]
where
\[
\begin{aligned}
E_1&=\{S_s=S_k\ (s\in A_1),\ S\text{ is constant on }A_2\},\\
E_2&=\{S_s=S_{k-1}+x_J\ (s\in A_1),\ S\text{ is constant on }A_2\}.
\end{aligned}
\]
Let $\mathcal K=A_1\cup A_2\cup\{k-1,k,J-1,J\}=\{t_0<t_1<\dots<t_a\}$ and use the labeling whose atoms are the blocks $\{t_{l-1}+1,\dots,t_l\}$, with free class the positions $\le t_0$ or $>t_a$. Then $S_{t_l}-S_{t_0}=y_1+\dots+y_l$, and the atoms $\{x_k\}$ and $\{x_J\}$ are singletons.

\begin{lemma}\label{lem:event}
$E_1=\{y\in H_1\}$ and $E_2=\{y\in H_2\}$, where $H_1,H_2$ are subgroups of $G^a$ defined by homogeneous linear equations in the prefix sums $F_l=y_1+\dots+y_l$.
\end{lemma}

\noindent The proof is in Appendix~\ref{app:config}.

\begin{figure}[t]
\centering
\begin{tikzpicture}[x=0.62cm,y=0.85cm,font=\footnotesize]
\fill[black!8] (8.5,-0.25) rectangle (15.5,4.1);
\node at (12,4.45) {window $\mathcal W=\{k,\dots,J-1\}$};
\draw[->] (0,-0.25)--(21,-0.25) node[right] {time};
\foreach \x/\l in {4/s,8/{k-1},9/k,15/{J-1},16/J,20/n} {\draw (\x,-0.13)--(\x,-0.37); \node[below,inner ysep=5pt] at (\x,-0.25) {$\l$};}
\draw[densely dotted] (0.3,2)--(20.6,2);
\draw[blue!60!black,thick] plot coordinates {(0,0.5)(1,1.3)(2,0.8)(3,1.5)(4,2)(5,2.7)(6,1.9)(7,1.2)(8,0.9)(9,2)(10,2.6)(11,1.6)(12,1.1)(13,1.7)(14,2.3)(15,1.5)(16,3.5)(17,3)(18,2.4)(19,3.1)(20,2.7)};
\draw[orange!80!black,thick,densely dashed] plot coordinates {(8,0.9)(9,2.9)(10,3.5)(11,2.5)(12,2)(13,2.6)(14,3.2)(15,2.4)(16,3.5)};
\fill[blue!60!black] (4,2) circle (2.6pt) (9,2) circle (2.6pt);
\draw[orange!80!black,thick,fill=white] (9,2.9) circle (2.6pt);
\draw[<->] (12,1.17)--(12,1.93); \node[below,inner sep=2pt] at (12,0.98) {$x_J-x_k$};
\node[above,blue!60!black] at (4,2.1) {$S_s$};
\end{tikzpicture}
\caption{The swap $\tau_{kJ}$ and the smallest configuration in $\mathcal O$ (schematic; the values lie in $G$). Solid: the partial sums of $\omega$. Dashed: those of $\tau\omega$, which differ only in the window, by $x_J-x_k\ne0$. The configuration $A_1=\{s\}$, $A_2=\{s,k\}$ asks for $S_s=S_k$ (dots). After the swap it asks in addition that the circle and the dots lie at the same height, which is impossible.}
\label{fig:swap}
\end{figure}
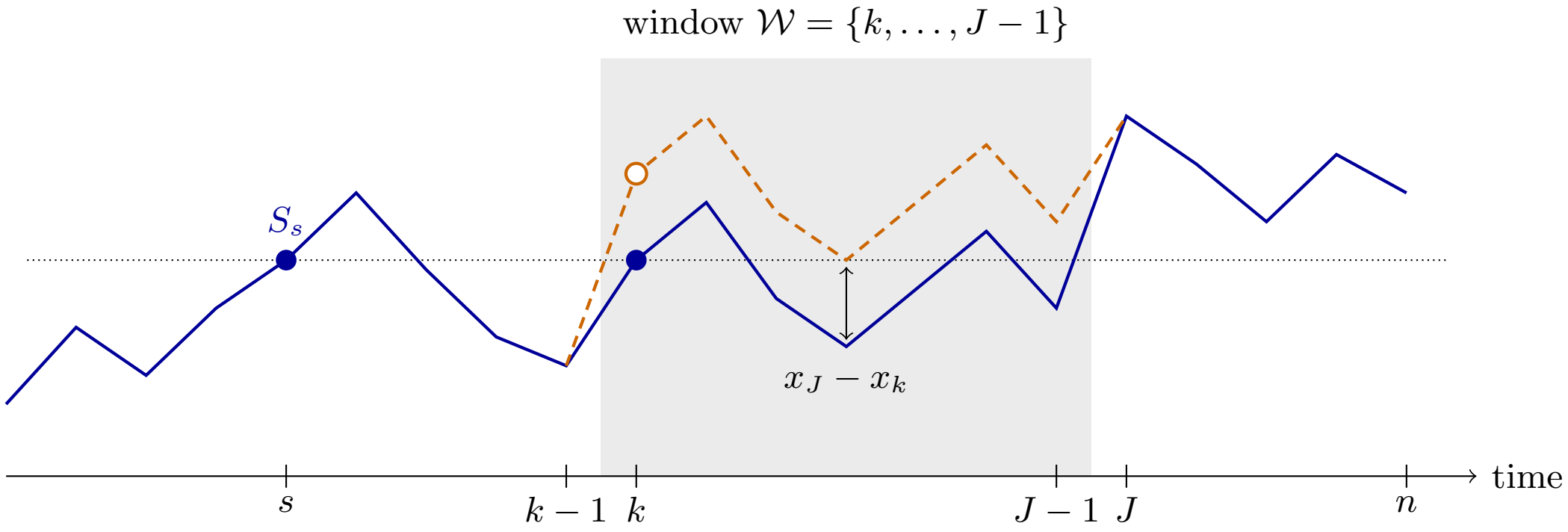

So Lemma~\ref{lem:block}(a) applies to both events, with the same labeling and the same set $S$ of small atoms (those with fewer than $L$ elements; this includes the two singletons when $L\ge2$). For a subgroup $H$, the fibre $\{z\in H:z_S=v\}$ is empty or a coset of the fibre over $0$. Hence $\mathcal E_S(H)$ is the size of the fibre over $0$ times the probability that the small-atom sums lie in the projection of $H$.

\begin{lemma}[good configurations]\label{lem:good}
Let $L\ge2$, suppose the free class has at least $L$ elements and $4aL\le n$, and suppose one of:
\begin{enumerate}[label=(M\arabic*),nosep]
\item $A_1\cap A_2=\emptyset$, and every small atom has both endpoints in $A_1$ or both outside $A_1$;
\item $k,J\notin A_2$, and the atoms that begin immediately after the times $k$ and $J$ are large.
\end{enumerate}
Then $\mathcal E_S(H_1)=\mathcal E_S(H_2)$, and $|\Pr(E_1)-\Pr(E_2)|\le2n^a(n+1)^{a+1}e^{-L/4}$.
\end{lemma}

\begin{proof}
Write $v_k,v_J$ for the sums of the singleton atoms $\{x_k\},\{x_J\}$ and $\delta=v_J-v_k$. In case (M1), shifting the prefix sums at the times of $A_1$ by $\delta$ maps the fibre of $H_1$ over $v$ bijectively onto the fibre of $H_2$ over $v$. Indeed, $F_s=F_k$ becomes $F_s-F_{k-1}=v_J$; the constancy on $A_2$ is untouched because $A_2\cap A_1=\emptyset$; and only atoms with exactly one endpoint in $A_1$ change, and these are large, so $v$ is unchanged. (The singleton $\{x_k\}$ has endpoint $k\notin A_1$, so (M1) also forces $k-1\notin A_1$.) If $t_0\in A_1$, the prefix sum at $t_0$ is $0$ by definition and cannot be shifted; shift instead the prefix sums at the times of $\mathcal K\setminus A_1$ by $-\delta$, which changes the same atom sums and gives the same bijection. In case (M2), changing the prefix sums at the single times $k$ and $J$ maps the fibre of $H_1$ over the vector $v$ with $v_k,v_J$ exchanged onto the fibre of $H_2$ over $v$; the change is absorbed by the large atoms that follow. The law of the small-atom sums is invariant under exchanging two small atoms of equal size, here both singletons, so again $\mathcal E_S(H_1)=\mathcal E_S(H_2)$. In both cases Lemma~\ref{lem:block}(a), with $\mathcal E_S\le n^a$, gives the bound.
\end{proof}

\begin{lemma}[the class $\mathcal O$]\label{lem:O}
Let $\mathcal O$ be the set of pairs with $A_1\cap A_2\ne\emptyset$ and $k\in A_2$. For $(A_1,A_2)\in\mathcal O$ we have $E_2=\emptyset$ and $E_1=\{S\text{ constant on }A_1\cup A_2\}$, so the straddling term equals $\Pc(A_1\cup A_2)$, where $\Pc(B)=\Pr(S\text{ is constant on }B)$.
\end{lemma}

\begin{proof}
If $s\in A_1\cap A_2$, then on $E_2$ we have $S_s=S_{k-1}+x_J$ and $S_s=S_k=S_{k-1}+x_k$, so $x_J=x_k$, which is impossible since $J\neq k$. (So $E_2=\emptyset$ although $H_2$ is a nonempty subgroup: every point of $H_2$ has equal coordinates at the two singleton atoms $\{x_k\}$ and $\{x_J\}$, and $y$ never does.) On $E_1$, $S$ is constant on $A_2\ni k$ and equal to $S_k$ on $A_1$.
\end{proof}

\paragraph{An example.} Figure~\ref{fig:swap} shows the smallest configurations in $\mathcal O$. Let $s<k$, $A_1=\{s\}$ and $A_2=\{s,k\}$. Then $E_1$ is the single equation $S_s=S_k$, with probability about $1/n$. But $E_2$ consists of the two equations $S_s=S_{k-1}+x_J$ and $S_s=S_k$, which force $x_J=x_k$, so $\Pr(E_2)=0$ and nothing cancels. The sign is $(-1)^3$, and the $k-1$ choices of $s$ contribute about $-(k-1)/n$ to $\Gamma_J$; this is the term of lowest order in $x$ in Lemma~\ref{lem:oid} below. Compare $A_1=\{s\}$ and $A_2=\{t,t'\}$ with $t<k<t'<J$ and $t\ne s$, so that $A_1\cap A_2=\emptyset$. Both $E_1$ and $E_2$ now consist of two independent equations, $S_t=S_{t'}$ and one equation for $S_s$. Both have probability about $n^{-2}$, and the difference is negligible unless some of the times involved are close together.

On $\mathcal O$ the rank $\mathrm{rk}_1$ of Lemma~\ref{lem:left}(a) below is one less than $\mathrm{rk}_2$; this is where the main term comes from. All remaining configurations are controlled by counting.

\begin{lemma}[leftover configurations and truncation]\label{lem:left}
Let $L\ge2$, $L+2\le k$, $k+L+1\le J$, $L'\ge6(a+1)\log(n+1)$ and $4(a+1)(L'+1)\le n$.
\begin{enumerate}[label=(\alph*),nosep]
\item Suppose $A_2\ne\emptyset$, and put
\[
\mathrm{rk}_1=|A_1\cup A_2|-1+\one[A_1\cap A_2\ne\emptyset,\ k\notin A_2],\qquad\mathrm{rk}_2=|A_1\cup A_2|-1+\one[A_1\cap A_2\ne\emptyset].
\]
Then $|H_1|\le n^{a-\mathrm{rk}_1}$. If $A_1\ne\emptyset$ and there is a \emph{pivot}, that is, a time $z\in\{k-1,J-1,J\}\setminus(A_1\cup A_2)$ with $z\ne t_0$, then $|H_2|\le n^{a-\mathrm{rk}_2}$. The numbers $\mathrm{rk}_1$ and $\mathrm{rk}_2$ differ only on $\mathcal O$.
\item If $(A_1,A_2)\notin\mathcal O$ and neither (M1) nor (M2) holds with a free class of size at least $L$, then $|\Pr(E_1)-\Pr(E_2)|\le\mathcal G(A_1\cup A_2)$ for an explicit function $\mathcal G$ of the union, and
\[
\sum_{|U|\le R}4^{|U|}\mathcal G(U)\le\frac{C(L^2+1)}{n}+\one[J>n-L]\,CL .
\]
\item If $\lfloor(a+1)/2\rfloor\ge7$, $4(a+6)(L'+1)\le n$ and $L'\ge6(a+6)\log(n+1)$, then $\E[C_a(\omega,\omega)+C_a(\omega,\tau\omega)]\le(a+1)^2\cdot64n^3\cdot8^{u}/u!$ with $u=\lfloor(a+1)/2\rfloor$.
\end{enumerate}
\end{lemma}

\begin{proof}
In brief: (a) each solution is determined by its prefix sums at one time of each class of forced equal partial sums, and for $H_2$ the equation defining the common value on $A_1$ also determines the prefix sum at the pivot; (b) a configuration that is neither in $\mathcal O$ nor good contains a further near-coincidence, which costs a factor $L/n$ in the count; (c) the same counting applied to all configurations of size $a$. The full proof, with $\mathcal G$ defined explicitly, is in Appendix~\ref{app:config}.
\end{proof}

With $u_R=\lfloor(R+2)/2\rfloor$, let
\[
\mathrm{GErr}(n,R,L)=(R+2)^2\cdot64n^3\cdot\frac{8^{u_R}}{u_R!}+(R+1)\bigl(4(n+1)\bigr)^R\cdot2n^{R+3}(n+1)^{R+4}e^{-L/4}+\frac{C(L^2+1)}n .
\]
The first term is the bound of Lemma~\ref{lem:left}(c) with $a=R+1$, the second collects Lemma~\ref{lem:good} over all good configurations, and the third is Lemma~\ref{lem:left}(b). Let
\[
\mathrm{OP}_k=\sum_{\substack{(A_1,A_2)\in\mathcal O\\|A_1|+|A_2|\le R}}(-1)^{|A_1|+|A_2|}\,\Pc(A_1\cup A_2).
\]

\begin{proposition}\label{prop:gamma}
Let $L\ge2$, $R\ge12$, $L'\ge6(R+7)\log(n+1)$, $4(R+7)(L'+1)\le n$ and $4(R+3)L\le n$. If $L+2\le k$ and $k+L+1\le J\le n$, then
\[
|\Gamma_J-\mathrm{OP}_k|\le\mathrm{GErr}(n,R,L)+\one[J>n-L]\,CL .
\]
\end{proposition}

\begin{proof}
Combine Lemma~\ref{lem:expand} (only straddling configurations remain), Lemma~\ref{lem:event}, and the three classes: $\mathcal O$ (Lemma~\ref{lem:O}), good configurations (Lemma~\ref{lem:good}), and the rest (Lemma~\ref{lem:left}(b)); the remainder is bounded by Lemma~\ref{lem:left}(c). Every configuration in $\mathcal O$ straddles the window, since $k\in\mathcal W$ and $A_1\cap A_2\subseteq[1,k-1]$.
\end{proof}

\section{The main term and the proof of Proposition~\ref{prop:key}}\label{sec:main}

\begin{lemma}\label{lem:oid}
For every real $x$,
\[
\sum_{\substack{A_1\subseteq[1,k-1],\ A_2\subseteq[1,n]\\k\in A_2,\ A_1\cap A_2\ne\emptyset}}(-1)^{|A_1|+|A_2|}x^{|A_1\cup A_2|}=-x(1-x)^{n-k}\bigl((1-x)^{k-1}-(1-2x)^{k-1}\bigr).
\]
\end{lemma}

\begin{proof}
The sum factorises over times. A time $t<k$ is in neither set, only in $A_1$, only in $A_2$, or in both, with weights $1,-x,-x,+x$. The time $k$ lies in $A_2$ only, with weight $-x$. A time $t>k$ is in $A_2$ or not, with weights $-x$ and $1$. Summing over all choices for $t<k$ gives $(1-x)^{k-1}$; the choices with no time in both sets give $(1-2x)^{k-1}$; and the condition $A_1\cap A_2\ne\emptyset$ is the difference.
\end{proof}

With $x=1/n$ and the factor $n$ from $\Pc(B)\approx n^{1-|B|}$, the right side becomes $-q^{n-k}(p_1-p_2)=-w_k(p_1-p_2)$. Let
\[
\mathrm{oErr}(n,R,L)=(R+1)\bigl(4(n+1)^2\bigr)^Re^{-L/2}+\frac{CL}n+(n+1)\frac{4^{\lfloor R/2\rfloor+1}}{\lfloor R/2\rfloor!}.
\]

\begin{lemma}\label{lem:OP}
If $L\le k-1$, $R\ge6$, $4R(L'+1)\le n$ and $L'\ge6R\log(n+1)$, then $|\mathrm{OP}_k+w_k(p_1-p_2)|\le\mathrm{oErr}(n,R,L)$.
\end{lemma}

\begin{proof}
Spread unions are handled by~\cite[Lemma~1]{B}, the others by counting, and the tail by Lemma~\ref{lem:oid}; see Appendix~\ref{app:config}.
\end{proof}

\begin{lemma}\label{lem:mid}
Let $L$, $R$, $L'$ be as in Proposition~\ref{prop:gamma}, let $R'\ge0$, and suppose $L+2\le k\le n-L-1$, $L_{R'}+k+1\le n$ and $4(R'+3)L_{R'}\le n$. Then, with $e_D=e_D(R',n)$,
\[
|\Theta_k|\le\mathrm{GErr}+\mathrm{oErr}+2e_1+e_2+\frac{(L+1)(L+1+\mathrm{oErr})+CL^2+1}{r}.
\]
\end{lemma}

\begin{proof}
By Lemma~\ref{lem:theta}(b), $\E[Z\iota_k]=\frac1r\sum_{J>k}\Gamma_J$. For the $r-1-L$ values $J\ge k+L+1$, Proposition~\ref{prop:gamma} and Lemma~\ref{lem:OP} give $\Gamma_J=-w_k(p_1-p_2)$ up to $\mathrm{GErr}+\mathrm{oErr}$, plus $CL$ for the at most $L$ values $J>n-L$. For the $L$ values $k<J\le k+L$, Lemma~\ref{lem:theta}(c) gives $|\Gamma_J|\le L$. By Lemma~\ref{lem:moments}, $w_k\E[\pi_k(1-\pi_k)]=w_k(1-\frac1r)(p_1-p_2)$ up to $2e_1+e_2$, which cancels the main term $\frac{r-1}r(-w_k)(p_1-p_2)$. Collect the errors.
\end{proof}

\begin{proof}[Proof of Proposition~\ref{prop:key}]
Let $T\ge\max(L+2,L_{R'}+2)$ and $2L\le n$. Split the sum $|\Delta|\le\sum_k|\Theta_k|$ of Lemma~\ref{lem:theta}(a) into $k\le L+1$, where $|\Theta_k|\le2n(k-1)/r+1$; the tail $r\le T$, where $|\Theta_k|\le r+1$; and the middle range, where Lemma~\ref{lem:mid} applies with $1/r\le1/T$. This gives
\[
|\Delta|\le(L+1)(4L+1)+T(T+1)+n\bigl(\mathrm{GErr}+\mathrm{oErr}+2e_1+e_2\bigr)+n\,\frac{(L+1)(L+1+\mathrm{oErr})+CL^2+1}{T}.
\]
Now let $\varepsilon>0$. Fix $R'$ with $2c_1(R',1)+c_1(R',2)<\varepsilon/2$, and choose
\begin{gather*}
c=\lceil\log(n+1)\rceil,\quad R=16c+12,\quad L=400(c+1)^2,\quad L'=\lceil6(R+7)\log(n+1)\rceil,\\ T=L+L_{R'}+2+\lceil e^{c/4}\rceil .
\end{gather*}
Then $R\asymp\log n$, $L,L'\asymp\log^2n$ and $T\asymp n^{1/4}$. In $n\,\mathrm{GErr}$, the truncation term is $O(n^{4}\log^2n)\,(8e/u)^u$ with $u=\lfloor(R+2)/2\rfloor\ge8\log(n+1)$, which tends to $0$ faster than any power of $n$. The good-configuration term is $e^{O(\log^2n)}$ with exponent at most $(48+o(1))c^2-100(c+1)^2$, which tends to $-\infty$. The remaining terms of $n\,\mathrm{GErr}$ and $n\,\mathrm{oErr}$ are $O(\log^4n)$. Next, $ne_D(R',n)\le nc_1(R',D)+O(\log n)$. Finally $T(T+1)=O(n^{1/2})$ and $n\log^4n/T=O(n^{3/4}\log^4n)$. Hence $|\Delta|\le\varepsilon n$ for all large $n$, uniformly over groups.
\end{proof}

\begin{remark}
Every error term except $n(2c_1(R',1)+c_1(R',2))$ is $O(n^{3/4+o(1)})$. Section~\ref{sec:rate} improves the bound to $|\Delta|\le n^{o(1)}$ by letting $R'$ grow with $n$ and by summing the errors of order $1/r$ over $k$ instead of using $1/r\le1/T$ (Lemma~\ref{lem:keyrate}).
\end{remark}

\section{A rate of convergence}\label{sec:rate}

\paragraph{A stopped martingale bound.} The factor $e^{t^2C/2}$ in Proposition~\ref{prop:mclt} limits it to bounded $t$. Stopping the martingale when its quadratic variation exceeds $\sigma^2+\delta$ removes this limitation, and comparing $e^{itS+t^2Q/2}$ step by step replaces $|t|^3c$ by $|t|c$.

\begin{proposition}\label{prop:stopped}
In the setting of Proposition~\ref{prop:mclt}, let $|t|c\le1$.
\begin{enumerate}[label=(\alph*),nosep]
\item If $Q\le\sigma^2+\delta$ pointwise, with $\delta\ge0$, then
\[
\bigl|\E e^{itS}-e^{-t^2\sigma^2/2}\bigr|\le e^{t^2\delta/2}\Bigl(8|t|c+\frac{t^2}2\,\E|Q-\sigma^2|\Bigr).
\]
\item For every $\delta>0$, with $\varepsilon=\E|Q-\sigma^2|$,
\[
\bigl|\E e^{itS}-e^{-t^2\sigma^2/2}\bigr|\le\frac{2\varepsilon}\delta+e^{t^2(\delta+c^2)/2}\Bigl(8|t|c+\frac{t^2}2\,\varepsilon\Bigr).
\]
\end{enumerate}
\end{proposition}

\begin{proof}
(a) Let $S_k=\sum_{j\le k}X_j$, $Q_k=\sum_{j\le k}X_j^2$ and $W_k=e^{itS_k+t^2Q_k/2}$, so $|W_k|=e^{t^2Q_k/2}$. For real $|x|\le1$, the bound $|e^{ix}-(1+ix)e^{-x^2/2}|\le2|x|^3$ gives $|e^{ix+x^2/2}-1-ix|\le4|x|^3$. Since $\E[W_{k-1}X_k]=0$ by the martingale condition,
\[
|\E W_K-1|\le\sum_k\E\bigl[e^{t^2Q_{k-1}/2}\,4|tX_k|^3\bigr]\le4|t|c\,\E\sum_ke^{t^2Q_{k-1}/2}\,t^2X_k^2\le8|t|c\,\E e^{t^2Q/2}.
\]
In the last step we used $e^{t^2Q_k/2}-e^{t^2Q_{k-1}/2}\ge\frac12e^{t^2Q_{k-1}/2}t^2X_k^2$, so that the sum telescopes. Now
\[
\E e^{itS}-e^{-t^2\sigma^2/2}=\E\bigl[e^{itS}\bigl(1-e^{t^2(Q-\sigma^2)/2}\bigr)\bigr]+e^{-t^2\sigma^2/2}\,(\E W_K-1).
\]
The second term is at most $8|t|c\,e^{t^2\delta/2}$, since $Q\le\sigma^2+\delta$. For the first use $|1-e^x|\le|x|e^a$ for $x\le a$, $a\ge0$. (b) Let $Y_k=X_k\one[\sum_{j<k}X_j^2\le\sigma^2+\delta]$. The indicator depends only on $X_1,\dots,X_{k-1}$, so $(Y_k)$ satisfies the martingale condition; $|Y_k|\le c$ and $\sum_kY_k^2\le\sigma^2+\delta+c^2$. Apply (a) to $(Y_k)$ with $\delta+c^2$ in place of $\delta$. The two arrays agree unless $Q>\sigma^2+\delta$, an event of probability at most $\varepsilon/\delta$; this costs $2\varepsilon/\delta$ in the characteristic function. On this event $\sigma^2+\delta<\sum_kY_k^2\le Q$, so $|\sum_kY_k^2-\sigma^2|\le|Q-\sigma^2|$ always, and $\E|\sum_kY_k^2-\sigma^2|\le\varepsilon$.
\end{proof}

\paragraph{Quantitative inputs.} Let $c=\lceil\log(n+1)\rceil$, so that $n+1\le e^c\le e(n+1)$.

\begin{lemma}\label{lem:quadrate}
\begin{enumerate}[label=(\alph*),nosep]
\item $|\sigma_n^2-\sigma^2|\le10/n$ for $n\ge2$. If also $4(R+3)L_R\le n$, then, with $e_D=e_D(R,n)$,
\begin{align*}
\E|Q-\sigma^2|&\le n^{-1/2}+\frac{L_R+3}n+\Bigl(\frac{1+\log n}n+3e_1+e_2\Bigr)^{1/2}+\frac{10}n,\\
\E V&\ge n\sigma_n^2-(1+\log n)-n(2e_1+e_2)-(L_R+3).
\end{align*}
\item For every $\eta>0$ there is an integer $K\ge1$ such that, with $R=\lfloor c/K\rfloor$, one has $e_D(R,n)\le e^{-(1-\eta)c}$ for $D\le2$ and all large $n$. Consequently, for $0<\eta\le\frac12$ and all large $n$, $\E|Q-\sigma^2|\le e^{-(1/2-\eta)c}$, uniformly over groups.
\end{enumerate}
\end{lemma}

\begin{proof}
(a) The first bound uses $e^{-1}\le q^{n-1}$ and $q^n\le e^{-1}$. For the second, start as in the proof of Proposition~\ref{prop:M}: $\E|Q-V/n|\le n^{-1/2}$ and $|V/n-\sigma_n^2|\le\frac1n\sum_k|\pi_k-q^{k-1}|$. At most $L_R+3$ values of $k$ are not covered by Lemma~\ref{lem:moments}, and for the others $\E|\pi_k-q^{k-1}|\le(1/r+3e_1+e_2)^{1/2}$ with $r=n-k+1$. By the Cauchy--Schwarz inequality for the sum over $k$, and since $\sum_{r\le n}1/r\le1+\log n$,
\[
\frac1n\sum_k\Bigl(\frac1r+3e_1+e_2\Bigr)^{1/2}\le\Bigl(\frac{1+\log n}n+3e_1+e_2\Bigr)^{1/2}.
\]
For the third, Lemma~\ref{lem:moments} and $p_2\le p_1^2$ give $\E[\pi_k(1-\pi_k)]\ge p_1(1-p_1)-1/r-(2e_1+e_2)$ for all but $L_R+3$ values of $k$; for these, use $\pi_k(1-\pi_k)\ge0\ge p_1(1-p_1)-1$. Multiply by $w_k^2\le1$ and sum.

(b) Take $K>2/\eta$. For $D\le2$, $c_1(R,D)\le5\cdot4^{R+1}/(R+1)!\le5(4e/(R+1))^{R+1}$. Once $4e/(R+1)\le e^{-K}$, this is at most $5e^{-K(R+1)}\le5e^{-c}$. Moreover $c_2(R,D)\le32(R+2)^26^R$ and $6^R\le e^{2R}\le e^{2c/K}$, while $L_R=O(c^2)$ and $1/n\le6e^{-c}$. Hence $e_D=O\bigl((c+1)^4e^{-(1-2/K)c}\bigr)$, which is at most $e^{-(1-\eta)c}$ for large $n$. The last claim follows from (a), applied with this $R$.
\end{proof}

\begin{lemma}\label{lem:keyrate}
For every $\eta>0$ and all large $n$, uniformly over groups, $|\Delta|\le e^{\eta c}$ and $\E B^2\le e^{\eta c}$. In particular $\E B^2=n^{o(1)}$.
\end{lemma}

\begin{proof}
Split $\sum_k|\Theta_k|$ as in the proof of Proposition~\ref{prop:key}, now with $T=L+L_{R'}+2$, but in the middle range keep the factor $1/r$ of Lemma~\ref{lem:mid} and sum it over $k$. This gives
\begin{multline*}
|\Delta|\le(L+1)(4L+1)+T(T+1)+n\bigl(\mathrm{GErr}+\mathrm{oErr}+2e_1+e_2\bigr)\\+(1+\log n)\bigl((L+1)(L+1+\mathrm{oErr})+CL^2+1\bigr).
\end{multline*}
Choose $c$, $R$, $L$, $L'$ as there, and $R'=\lfloor c/K\rfloor$ with the $K$ of Lemma~\ref{lem:quadrate}(b) for $\eta/2$. Then $L$, $T$ and $n(\mathrm{GErr}+\mathrm{oErr})$ are bounded by powers of $c$, and $n(2e_1+e_2)\le3ne^{-(1-\eta/2)c}\le3e^{\eta c/2}$. So $|\Delta|\le O(c^5)+3e^{\eta c/2}\le e^{\eta c}$ for large $n$. For $\E B^2$, use Lemma~\ref{lem:EB2}: $\Var N\le\sigma^2n+O(\log^2n)$ and $(\E N-c(n))^2=O(\log^2n)$ by~\cite{B}, while $\E V\ge\sigma^2n-O(c^2)-3e^{\eta c/2}$ by Lemma~\ref{lem:quadrate}. The terms $\sigma^2n$ cancel, and the rest is at most $e^{\eta c}$ for large $n$.
\end{proof}

\begin{proof}[Proof of Theorem~\ref{thm:rate}]
If $\varepsilon\ge\frac12$, or if $|t|>\sqrt n$, the right side is at least $2$ for a suitable constant, and there is nothing to prove. Let $\varepsilon<\frac12$, $|t|\le\sqrt n$ and $y=e^{-(1/2-\varepsilon)c}\le n^{-1/2+\varepsilon}$; note that $n^{-1/2}\le3y$. By Lemma~\ref{lem:keyrate} with $\eta=2\varepsilon$, $\E B^2/n\le6e^{-(1-2\varepsilon)c}=6y^2$, so as in the proof of Theorem~\ref{thm:clt}, $|\varphi_n(t)-\E e^{itM/\sqrt n}|\le|t|(\E B^2/n)^{1/2}\le3|t|y$. Apply Proposition~\ref{prop:stopped}(b) to $X_k=w_k\iota_k/\sqrt n$, with increments bounded by $n^{-1/2}\le3y$, with $\delta=1/(1+t^2)$, and with $\E|Q-\sigma^2|\le y$ (Lemma~\ref{lem:quadrate}(b)). Since $t^2\delta\le1$ and $t^2/n\le1$, the exponential factor is at most $e\le3$, and the bound is at most
\[
2(1+t^2)y+72|t|y+\tfrac32t^2y .
\]
Altogether $|\varphi_n(t)-e^{-\sigma^2t^2/2}|\le38(1+|t|)^2y$ for all large $n$; small $n$ are absorbed into the constant, since both characteristic functions have modulus at most $1$.
\end{proof}

\begin{proof}[Proof of Corollary~\ref{cor:rate}]
We use Esseen's smoothing inequality in the following form, with Gaussian smoothing. Let $\mu$ be a probability measure on $\mathbb R$ with characteristic function $\varphi$ and distribution function $F$, let $\psi(t)=e^{-\sigma^2t^2/2}$, and let $v>0$. If $t\mapsto e^{-vt^2/2}|\varphi(t)-\psi(t)|/|t|$ is integrable (otherwise the right side below is infinite and there is nothing to prove; the formal version states integrability as a hypothesis), then
\begin{equation}\label{eq:smoothing}
\sup_x\bigl|F(x)-\Phi(x/\sigma)\bigr|\le\frac2\pi\int_{\mathbb R}e^{-vt^2/2}\,\frac{|\varphi(t)-\psi(t)|}{|t|}\,dt+\frac{6\sqrt v}{\sigma}.
\end{equation}
To see this, let $\beta=\pi^{-1}\int e^{-vt^2/2}|\varphi-\psi|/|t|\,dt$. Writing the Gaussian density as a Fourier integral and using Fubini's theorem, $(\mu*\mathcal N(0,v))(a,b]=(2\pi)^{-1}\int e^{-vt^2/2}\varphi(t)\int_a^be^{-ity}\,dy\,dt$, and $|\int_a^be^{-ity}dy|\le2/|t|$; subtracting the same identity for $\mathcal N(0,\sigma^2)$ and letting $a\to-\infty$ shows that the distribution functions $F*\mathcal N(0,v)$ and $\Phi(\cdot/\sigma)*\mathcal N(0,v)$ differ by at most $\beta$. Let $D=\sup_x|F(x)-\Phi(x/\sigma)|$ and $\delta=2\sqrt v$. If $F(x_0)-\Phi(x_0/\sigma)=s$, then $F(x_0+\delta-u)-\Phi((x_0+\delta-u)/\sigma)\ge s-2\delta/\sigma$ for $|u|\le\delta$, since $F$ is nondecreasing and $\Phi(\cdot/\sigma)$ is $1/\sigma$-Lipschitz, and it is at least $-D$ for all $u$. By Chebyshev's inequality $\mathcal N(0,v)$ gives mass at most $1/4$ to $\{|u|>\delta\}$, so integrating against $\mathcal N(0,v)$ gives $\beta\ge\frac34(s-2\delta/\sigma)-\frac14D$ when $s\ge2\delta/\sigma$. The same holds for $\Phi(x_0/\sigma)-F(x_0)$, using $x_0-\delta$. Hence $D\le\frac43\beta+\frac{2\delta}\sigma+\frac D3$, which is~\eqref{eq:smoothing}.

Apply~\eqref{eq:smoothing} to the law of $X=(N-c(n))/\sqrt n$, $n\ge3$. Since $0\le N,c(n)\le n$ we have $|X|\le\sqrt n$, so $|\varphi_n(t)-1|\le\sqrt n\,|t|$ and $|\varphi_n(t)-\psi(t)|\le(\sqrt n+1)|t|$ for $|t|\le1$; in particular the integrand in~\eqref{eq:smoothing} is bounded near $0$, and integrable. Let $0<a<\frac16$, take $T_*=n^a$ and $\sqrt v=n^{-a}\log n$, and split the integral at $|t|=1/n$ and $|t|=T_*$. The part $|t|\le1/n$ is at most $2(\sqrt n+1)/n\le4n^{-a}$. On $1/n<|t|\le T_*$, Theorem~\ref{thm:rate} with $\varepsilon=\frac12-3a$ bounds the integrand by $4C_\varepsilon T_*^2n^{-3a}/|t|$, which integrates to at most $16C_\varepsilon\,n^{-a}\log n$. On $|t|>T_*$ we use $|\varphi_n-\psi|\le2$ and $e^{-vt^2/2}\le e^{-vT_*^2/4}e^{-vt^2/4}$, which gives at most $8e^{-\log^2n/4}=O(n^{-a})$. Hence $\sup_x|\Pr(X\le x)-\Phi(x/\sigma)|=O(n^{-a}\log n)$; for $n=2$ the bound holds trivially. Since $a<\frac16$ was arbitrary, the logarithm can be absorbed by a slightly larger $a$.

For $(N-\E N)/\sqrt{\Var N}$, write $\Pr\bigl((N-\E N)/\sqrt{\Var N}\le x\bigr)=\Pr\bigl(X\le\sigma(ax+b)\bigr)$ with $a=\sqrt{\Var N/(\sigma^2n)}$ and $b=(\E N-c(n))/(\sigma\sqrt n)$. By~\cite[Theorems~1 and~3]{B}, $|b|=O(\log n/\sqrt n)$ and $|a-1|\le|a^2-1|=O(\log^2n/n)$; when $|a^2-1|>1/2$ the bound is trivial. Since $\Phi$ is $1$-Lipschitz and $|\Phi(ax)-\Phi(x)|\le|a-1|\,|x|e^{-x^2/8}\le2|a-1|$ for $\frac12\le a\le2$, the change of location and scale costs $O(\log n/\sqrt n)$.
\end{proof}

\section{The first \texorpdfstring{$m$}{m} steps and the finite-dimensional distributions}\label{sec:prefix}

Throughout this section $1\le m\le n$, $q=1-\frac1n$, $c_m=n(1-q^m)$, $Z_m=n-N_m$, $t_2$ is the number of elements $g\in G$ with $2g=0$, and $\eta=(t_2-1)/(n-1)\in[0,1]$. Most of the argument for $N=N_n$ goes through for $N_m$ after one change: every set of times is restricted to $[1,m]$, and the weights $w_k=q^{n-k}$ become $w_k^{(m)}=q^{m-k}$. We describe the three places where something new happens.

\subsection{Mean and variance}

\begin{proposition}\label{prop:prefixmv}
There is an absolute constant $C$ such that for every finite abelian group of order $n$ and every $2\le m\le n$,
\begin{align*}
\Bigl|\E N_m-c_m-\eta\,\frac{(m-2)q^{m-3}}n\Bigr|&\le\frac{C\log^2(n+1)}n,\\
\bigl|\Var N_m-V_{\mathrm{occ}}(n,m)\bigr|&\le C\log^2(n+1),
\end{align*}
where $V_{\mathrm{occ}}(n,m)=nq^m+n(n-1)\bigl(1-\tfrac2n\bigr)^m-n^2q^{2m}$.
\end{proposition}

$V_{\mathrm{occ}}(n,m)$ is the variance of the number of occupied urns when $m$ balls are thrown into $n$ urns. For $m=n$ the first estimate agrees with~\cite[Theorem~2]{B} up to $O(1/n)$, since $(n-2)q^{n-3}/n=e^{-1}+O(1/n)$; for $m=\alpha n$ the correction tends to $\eta\alpha e^{-\alpha}$.

\begin{proof}[Outline]
\emph{The mean.} The Bonferroni expansion of~\cite{B} applies with the sets of times restricted to $[1,m]$: $\E N_m$ is approximated by alternating sums of $C^{(m)}_j=\sum_{K\subseteq[1,m],|K|=j}\Pr(S\text{ constant on }K)$. The estimates of~\cite{B} for a single $K$ do not depend on $m$, and their total over $K\subseteq[1,m]$ is at most the total over $K\subseteq[1,n]$. The main terms are $\binom mj n^{1-j}$, with alternating sum $c_m$. The second-order term comes from the sets $K$ with an internal gap of size $2$; there are $(m-2)\binom{m-3}{j-2}$ of them, and summing over $j$ gives the correction $\eta(m-2)q^{m-3}/n$.

\emph{The variance.} As in~\cite[Theorem~3]{B}, $\Var N_m=\E Z_m(Z_m-1)+\E Z_m-(\E Z_m)^2$, and $\E Z_m(Z_m-1)$ is expanded by a two-variable Bonferroni inequality into pair moments $F_{a,c}$, truncated at $a,c\le R=2\lfloor\log_2n\rfloor+2$. Each entry satisfies
\[
(-1)^{a+c}\E F_{a,c}=n(n-1)\binom m{a+c}\binom{a+c}a\Bigl(-\frac1n\Bigr)^{a+c}-(t_2-1)\,d_{a,c}+O\bigl(4^{-a-c}\log^2n\bigr),
\]
where $d_{a,c}=(-1)^{a+c}\bigl[\binom{a+c-2}a+\binom{a+c-2}{a-2}\bigr](m-2)\binom{m-3}{a+c-2}n^{1-a-c}$ comes from the size-$2$ gaps. Both double sums can be computed exactly over a square $[0,N_0]^2$ with $N_0\ge m$. The first gives $n(n-1)(1-\frac2n)^m$, by $\sum_{a,c}\binom m{a+c}\binom{a+c}ax^{a+c}=(1+2x)^m$. The second gives $2(m-2)(1-\frac2n)^{m-3}/n$, by the same identity applied to $m-3$, once for each of the two binomial coefficients in $d_{a,c}$. Truncating to $[0,R]^2$ costs $O(1)$, so
\[
\E Z_m(Z_m-1)=n(n-1)\Bigl(1-\frac2n\Bigr)^m-2(t_2-1)\frac{m-2}n\Bigl(1-\frac2n\Bigr)^{m-3}+O(\log^2n).
\]
Combined with the mean, all terms of order $n$ and $\log^2n$ cancel except
\[
2\eta\,\frac{m-2}n\Bigl(nq^{2m-3}-(n-1)\Bigl(1-\frac2n\Bigr)^{m-3}\Bigr),
\]
which is at most $3$ in absolute value for $n\ge4$, because $q^2=(1-\frac2n)\bigl(1+\frac1{n(n-2)}\bigr)$ and $nq=n-1$.
The complete proof is in Appendix~\ref{app:prefix}.
\end{proof}

\subsection{The key estimate}

Let $\Psi_k^{(m)}=n-U_kq^{m-k}$ for $k\le m$. Then $\Psi^{(m)}_m=N_m$ and $\Psi^{(m)}_0=c_m$, and the proof of Lemma~\ref{lem:dec} gives
\[
N_m-c_m=M_m+B_m,\qquad M_m=\sum_{k\le m}w^{(m)}_k\iota_k,\qquad B_m=\sum_{k\le m}w^{(m)}_k\Bigl(\pi_k-\frac{U_{k-1}}n\Bigr).
\]
Lemma~\ref{lem:EB2} holds with $\Delta_m=\sum_{k\le m}w^{(m)}_k\bigl(\E[N_m\iota_k]-w^{(m)}_k\E[\pi_k(1-\pi_k)]\bigr)$, and Lemma~\ref{lem:theta} with $\Theta^{(m)}_k=\E[Z_m\iota_k]+w^{(m)}_k\E[\pi_k(1-\pi_k)]$ and $\Gamma_J=\E[\xi_k(Z_m-Z_m\circ\tau_{kJ})]$. The transposition $\tau_{kJ}$ still ranges over all $J\ge k$, also beyond $m$; it moves the partial sums at the times $[k,J)\cap[1,m]$.

\begin{proposition}\label{prop:keyP}
$\Delta_m=o(n)$, uniformly over finite abelian groups of order $n$ and over $m\le n$.
\end{proposition}

\begin{proof}[Outline]
We run Sections~\ref{sec:theta}--\ref{sec:main} for an arbitrary set of times $X$ in place of $[1,n]$; here $X=[1,m]$. The Bonferroni expansion of $\xi_kZ_m$ runs over configurations $(A_1,A_2)$ with $A_2\subseteq X$. Lemmas~\ref{lem:expand}--\ref{lem:O} and the leftover bounds of Lemma~\ref{lem:left} concern a single configuration, so they apply unchanged. Every bound that is summed over configurations has nonnegative terms, so the sum over $A_2\subseteq X$ is at most the sum over $A_2\subseteq[1,n]$, which was bounded before. The only new computation is the O-class identity. If $k\in X$ and $[1,k-1]\subseteq X$, the proof of Lemma~\ref{lem:oid} gives
\[
\sum_{\substack{A_1\subseteq[1,k-1],\ A_2\subseteq X\\k\in A_2,\ A_1\cap A_2\ne\emptyset}}(-1)^{|A_1|+|A_2|}x^{|A_1\cup A_2|}=-x(1-x)^{|X\cap(k,n]|}\bigl((1-x)^{k-1}-(1-2x)^{k-1}\bigr).
\]
For $X=[1,m]$ and $x=1/n$, $n$ times the right side is $-q^{m-k}(p_1-p_2)=-w^{(m)}_k(p_1-p_2)$, which cancels the new weight in $\Theta_k^{(m)}$ exactly as in Lemma~\ref{lem:mid}. The crude bounds of Lemma~\ref{lem:theta}(c)--(d) hold for $Z_m$ as well: $|Z_m-Z_m\circ\tau_{kJ}|\le J-k$, and $|\E[N_m\iota_k]|\le m-k+1$. All error terms are those of Proposition~\ref{prop:key}, so the bound is uniform in $m$.
The complete proof is in Appendix~\ref{app:prefix}.
\end{proof}

\subsection{Proofs of Theorems~\ref{thm:prefix} and~\ref{thm:joint}}

\paragraph{The martingale part.} With $\lambda\in\mathbb R^d$ and $m_1,\dots,m_d\le n$, put $\varpi_l=\sum_i\lambda_i\one[l\le m_i]q^{m_i-l}$, so that $\sum_i\lambda_iM_{m_i}=\sum_{l\le n}\varpi_l\iota_l$ and $|\varpi_l|\le\Lambda=\sum_i|\lambda_i|$. The proof of Proposition~\ref{prop:M}, with the weights $w_l^2\le1$ replaced by $\varpi_l^2\le\Lambda^2$, shows that the quadratic variation of $\sum_l\varpi_l\iota_l/\sqrt n$ is within $o(1)$ in $L^1$, uniformly, of
\[
\frac1n\sum_{l\le n}\varpi_l^2\,q^{l-1}(1-q^{l-1})=\sum_{i,i'}\lambda_i\lambda_{i'}C_n(m_i,m_{i'}),\qquad C_n(a,b)=q^{a\vee b-1}\bigl(1-q^{a\wedge b}\bigr)-\frac{a\wedge b}n\,q^{a+b-2},
\]
an exact geometric sum. If $m_i/n\to\alpha_i>0$, then $q^{m_i}\to e^{-\alpha_i}$ and $C_n(m_i,m_{i'})\to K(\alpha_i,\alpha_{i'})$. Proposition~\ref{prop:mclt} gives $\sum_i\lambda_iM_{m_i}/\sqrt n\Rightarrow\mathcal N(0,\lambda^{\mathsf T}K\lambda)$. In particular $\lambda^{\mathsf T}K\lambda\ge0$, as a limit of variances, so $K$ is positive semidefinite.

\paragraph{The bias.} By Lemma~\ref{lem:EB2} for $N_m$, Proposition~\ref{prop:prefixmv}, Proposition~\ref{prop:keyP} and $|V_{\mathrm{occ}}(n,m)-nC_n(m,m)|\le20$ for $n\ge4$, we get $\E B_m^2=o(n)$ uniformly over groups and $2\le m\le n$. Hence $\E\bigl(\sum_i\lambda_iB_{m_i}\bigr)^2\le d\sum_i\lambda_i^2\E B_{m_i}^2=o(n)$.

\begin{proof}[Proof of Theorems~\ref{thm:prefix} and~\ref{thm:joint}]
Since $m_{i,j}/n_j\to\alpha_i>0$, eventually $m_{i,j}\ge2$ for all $i$. As in the proof of Theorem~\ref{thm:clt}, the characteristic function of $\sum_i\lambda_i(N_{m_i}-c_{m_i})/\sqrt n$ differs from that of $\sum_i\lambda_iM_{m_i}/\sqrt n$ by at most $|t|\,(\E(\sum_i\lambda_iB_{m_i})^2/n)^{1/2}\to0$. So every linear combination converges to $\mathcal N(0,\lambda^{\mathsf T}K\lambda)$, and the Cram\'er--Wold device (through characteristic functions) gives Theorem~\ref{thm:joint}. Theorem~\ref{thm:prefix} is the case $k=1$, with $K(\alpha,\alpha)=\sigma_\alpha^2$.
\end{proof}

\paragraph{Numerical check.} For $n=4096$ and $m=n/2$ we have $\sigma_{1/2}^2n=224.10$ and $V_{\mathrm{occ}}(n,m)=224.08$. From $2\cdot10^5$ random orderings the sample variance of $N_m$ was $223.7\pm0.7$ for $\mathbb Z_{4096}$ and $224.0\pm0.7$ for $(\mathbb Z_2)^{12}$, and the sample mean of $N_m-c_m$ was $0.003\pm0.033$ and $0.288\pm0.033$, against the predictions $0.0001$ and $\eta\alpha e^{-\alpha}\approx0.303$ of Proposition~\ref{prop:prefixmv}.

\section{Numerical experiments}\label{sec:num}

These experiments illustrate the results and are not used in the proofs or in the formal verification. The simulation code, with all random seeds, is included in the ancillary files (folder \path{simulations}).

\begin{figure}[t]
\centering
\includegraphics[width=\textwidth]{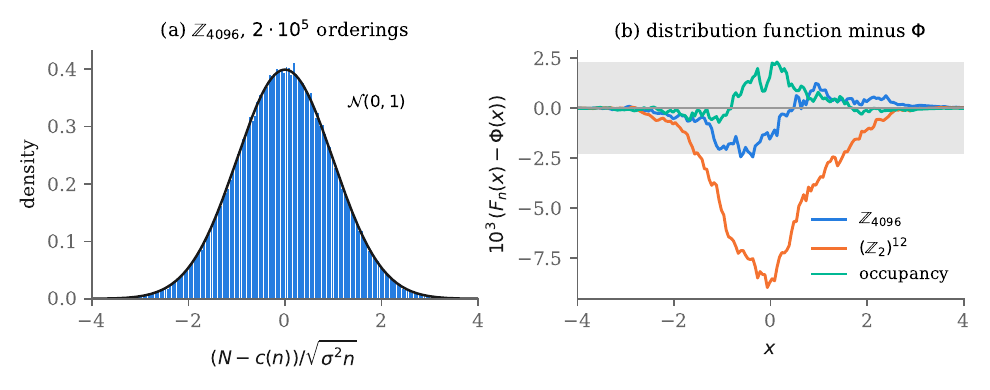}
\caption{(a) Histogram of $(N-c(n))/\sqrt{\sigma^2n}$ for $\mathbb Z_{4096}$ from $2\cdot10^5$ random orderings, against the standard normal density. (b) Empirical distribution function minus $\Phi$ (with continuity correction), for $\mathbb Z_{4096}$, $(\mathbb Z_2)^{12}$ and the occupancy count with $n=4096$, each from $2\cdot10^5$ samples; the grey band is $\pm2$ standard errors at the median. The dip for $(\mathbb Z_2)^{12}$ is the mean shift $(t_2-1)/(e(n-1))\approx0.37$ of~\cite[Theorem~2]{B} (about $0.019$ standard deviations), which the centring at $c(n)$ does not include; here $t_2$ is the number of $g\in G$ with $2g=0$.}
\label{fig:dist}
\end{figure}

\paragraph{Shape of the distribution.} For eight groups of orders $256$, $1024$, $4095$ and $4096$ (cyclic groups, elementary abelian $2$-groups and $(\mathbb Z_2)^6\oplus\mathbb Z_{64}$), we sampled $10^6$ random orderings each. The sample skewness and excess kurtosis of $N$ were within $0.007$ of zero (standard errors $0.0024$ and $0.005$). The sample variance was $\Var N/n\in[0.0953,0.0972]$, against $\sigma^2=0.09720$. After standardizing by the sample mean and the sample variance, the maximal distance between the empirical distribution function and the normal one (with continuity correction) was below $0.001$ in all eight cases. With the centring $c(n)$ and the variance $\sigma^2n$ of Theorem~\ref{thm:clt} it was at most $0.002$ for the cyclic groups and for $(\mathbb Z_2)^6\oplus\mathbb Z_{64}$, and $0.030$, $0.015$ and $0.009$ for $(\mathbb Z_2)^8$, $(\mathbb Z_2)^{10}$ and $(\mathbb Z_2)^{12}$, where the mean shift of~\cite[Theorem~2]{B}, about $1/e$, dominates; Figure~\ref{fig:dist} shows this normalization for $n=4096$. The variance is slightly below that of the occupancy count at small $n$: for $n=256$ it was $0.0961n$ for $\mathbb Z_{256}$ and $0.0953n$ for $(\mathbb Z_2)^8$, against $0.0973n$ (standard error $0.00014n$). At $n=1024$ the deficit was at most $0.0005n$, and at $n=4095$ and $4096$ it was within two standard errors of zero. This is consistent with the error term $O(\log^2n)$ of~\cite[Theorem~3]{B}.

\begin{figure}[t]
\centering
\includegraphics[width=0.55\textwidth]{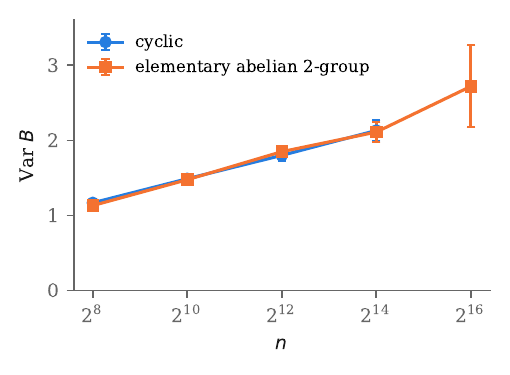}
\caption{$\Var B$ against $n$ (logarithmic scale), computed exactly along random orderings: from $4\cdot10^4$ orderings at $n=2^8$ down to $2\cdot10^3$ at $n=2^{14}$ and $200$ at $n=2^{16}$. Error bars are $\pm2$ standard errors. The growth is consistent with $\Var B=O(\log n)$, against $\Var N\approx0.097n$.}
\label{fig:varB}
\end{figure}

\paragraph{The decomposition.} Computing $M$ and $B$ exactly along simulated orderings (Figure~\ref{fig:varB}) gave $\Var B\approx1.17$, $1.49$, $1.80$ and $2.13$ for cyclic groups of orders $2^8$, $2^{10}$, $2^{12}$ and $2^{14}$, and $1.13$, $1.48$, $1.85$, $2.11$ and $2.7$ for elementary abelian $2$-groups of orders $2^8,\dots,2^{16}$, against $\Var N\approx0.097n$. So $\Var B$ appears to grow like $\log n$, in line with the bound $\E B^2=n^{o(1)}$ of Lemma~\ref{lem:keyrate}. The individual bias terms are not small: $n\,\E(\pi_k-U_{k-1}/n)^2\approx0.06$, $0.25$ and $0.75$ at $k=n/4$, $n/2$ and $3n/4$. So the crude bound $\bigl(\sum_k\|w_k(\pi_k-U_{k-1}/n)\|_2\bigr)^2$ is of order $n$, and the smallness of $B$ comes from cancellation, which the proof captures through the class $\mathcal O$.

\section{Machine-checked proof in Lean}\label{sec:lean}

Theorems~\ref{thm:clt}--\ref{thm:joint}, Corollaries~\ref{cor:unif} and~\ref{cor:rate} and every lemma and proposition of this paper are formally proved in Lean~4~\cite{Lean4} with Mathlib~\cite{Mathlib}. The development compiles with no \texttt{sorry}, and \texttt{\#print axioms} reports only Lean's standard axioms \texttt{propext}, \texttt{Classical.choice} and \texttt{Quot.sound} for each of the $104$ results named in the table of Appendix~\ref{app:lean}, which matches the statements of the paper with their formal versions; the ancillary file \path{LevConjecture/CLT/Audit.lean} prints exactly this list. The headline statement is
{\small
\begin{verbatim}
theorem clt (Gs : ℕ → Type) [∀ j, AddCommGroup (Gs j)]
    [∀ j, Fintype (Gs j)] [∀ j, DecidableEq (Gs j)]
    (hG : Tendsto (fun j => Fintype.card (Gs j)) atTop atTop) :
    TendstoInDistribution
      (fun j (σ : Fin (Fintype.card (Gs j)) ≃ Gs j) =>
        ((Ndist (σ : Fin (Fintype.card (Gs j)) → Gs j) : ℝ)
            - cN (Fintype.card (Gs j)))
          / Real.sqrt (Fintype.card (Gs j)))
      atTop (id : ℝ → ℝ)
      (fun j => uniformOn (Set.univ : Set (Fin (Fintype.card (Gs j)) ≃ Gs j)))
      (gaussianReal 0 sig2nn)
\end{verbatim}
}
\noindent Here an ordering is a bijection \texttt{Fin n ≃ G}, \texttt{Ndist} counts the distinct partial sums (as in~\cite{B}), \texttt{cN n} is $c(n)$, \texttt{sig2nn} is $\sigma^2=e^{-1}-2e^{-2}$ as a nonnegative real, and \texttt{TendstoInDistribution} and \texttt{gaussianReal} are Mathlib's convergence in distribution and normal law. The statement is quantified over sequences of groups in \texttt{Type}, which loses nothing, since every finite group is isomorphic to one in \texttt{Type}. In Lean, positions and times are indexed from $0$: the time $k$ of the paper is \texttt{κ = k-1} (or \texttt{i = k-1}), and position $J$ is \texttt{j = J-1}. The Lean statements carry the explicit constants and side conditions given in the paper. Theorem~\ref{thm:rate} is \texttt{clt\_rate}: for every $\varepsilon>0$ it states $\exists\,C$ such that, for every group \texttt{G} and every real \texttt{t}, the norm of the difference between Mathlib's \texttt{charFun} of the law of $(N-c(n))/\sqrt n$ at \texttt{t} and $e^{-t^2\sigma^2/2}$ is at most $C(1+|t|)^2n^{-1/2+\varepsilon}$, with real powers \texttt{rpow}. Theorem~\ref{thm:prefix} is \texttt{clt\_prefix}, with \texttt{NdistP σ m} the number of distinct values among the first $m$ partial sums and \texttt{cP n m} $=c_m$; Theorem~\ref{thm:joint} is \texttt{clt\_joint}, whose limit is Mathlib's \texttt{multivariateGaussian 0 (Kmat αs)} on \texttt{EuclideanSpace ℝ (Fin k)} (here \texttt{k} is the dimension $d$). Mathlib defines \texttt{multivariateGaussian m S} as a point mass when \texttt{S} is not positive semidefinite; the proof of \texttt{clt\_joint} shows that \texttt{Kmat αs} is positive semidefinite, so the limit is the intended Gaussian. Corollary~\ref{cor:unif} is \texttt{clt\_uniform}: for every $\varepsilon>0$ there is $n_0$ such that for every group \texttt{G} of order at least $n_0$ and every real \texttt{x}, the probability under \texttt{uniformOn} of the event $(N-\E N)/\sqrt{\Var N}\le x$ differs from \texttt{cdf (gaussianReal 0 1) x} by less than $\varepsilon$, where $\E N$ and $\Var N$ are the definitions \texttt{EN} and \texttt{VarN} of~\cite{B}. Corollary~\ref{cor:rate} is \texttt{clt\_kolmogorov} and \texttt{clt\_kolmogorov\_std}: for every $0<a<\frac16$ there is $C$ such that for every group of order $n\ge2$ and every real $x$ the corresponding difference is at most $C\,n^{-a}$ (with \texttt{rpow}).

Every result is also proved in the text; the longer proofs, of Lemmas~\ref{lem:event}, \ref{lem:left} and~\ref{lem:OP} and of Propositions~\ref{prop:prefixmv} and~\ref{prop:keyP}, are in Appendices~\ref{app:config} and~\ref{app:prefix}, which follow the formal proofs. Where the text writes an absolute constant $C$, the formal statement has an explicit value. The following are not formal statements and are not checked: the numerical experiments of Section~\ref{sec:num} and the numerical check in Section~\ref{sec:prefix}; the example after Lemma~\ref{lem:O} and the two remarks, which only illustrate the proof; statements about the literature; and the remarks and expectations in Section~\ref{sec:open}.

The development builds on the formalization of~\cite{B}, whose results \texttt{main\_theorem} and \texttt{variance\_thm} (Theorems~1 and~3 there), and whose character-sum and conditioning lemmas it uses. The new code has about $19{,}650$ lines: the standalone library \texttt{MartingaleCLT} ($4$ files and an axiom audit, about $800$ lines), which depends only on Mathlib and can be reused elsewhere; and \path{LevConjecture/CLT} ($11$ files plus an axiom audit, about $4{,}600$ lines, for Sections~\ref{sec:dec}--\ref{sec:red}, and $27$ files in \path{LevConjecture/CLT/TwoTime}, about $6{,}600$ lines, for Sections~\ref{sec:theta}--\ref{sec:main}, $4$ files in \path{LevConjecture/CLT/Rate}, about $1{,}300$ lines, for Section~\ref{sec:rate}, $3$ files in \path{LevConjecture/CLT/Esseen} (namespace \texttt{Esseen}, depending only on Mathlib), about $850$ lines, for inequality~\eqref{eq:smoothing}, and, for Section~\ref{sec:prefix}, $4$ files in \path{LevConjecture/Prefix}, about $2{,}300$ lines, and $6$ files in \path{LevConjecture/CLT/Prefix}, about $3{,}200$ lines). It is built with Lean \texttt{v4.38.0-rc2} (pinned in \texttt{lean-toolchain}) and Mathlib commit \texttt{3b556f81} (pinned in \texttt{lake-manifest.json}); \texttt{lakefile.toml} declares the two libraries. All source files, including those of~\cite{B}, are included as ancillary files with this arXiv submission. Running \texttt{lake exe cache get}, \texttt{lake build} and then \path{lake env lean LevConjecture/CLT/Audit.lean} rebuilds the proof and prints the axioms of all results in the table of Appendix~\ref{app:lean}. A maintained copy is at \url{https://github.com/andreibrash/lev-conjecture}; its release \texttt{clt-v1.2} has the same Lean and build files as the ancillary files of this version, and its continuous-integration run rebuilds the development and repeats both axiom audits.

\section{Further questions}\label{sec:open}

\paragraph{The optimal rate.} Englund~\cite{Englund} proved a Berry--Esseen bound of order $n^{-1/2}$ for the occupancy count. By Lemma~\ref{lem:keyrate} the bias contributes only $n^{-1/2+o(1)}$ to the characteristic function, so the exponent $\frac16$ in Corollary~\ref{cor:rate} comes from the martingale part. For a general martingale with bounded increments, Mourrat~\cite{Mourrat} bounds the Kolmogorov distance in terms of the $p$-th moment of the deviation of the conditional variance, and shows that the exponent $1/(2p+1)$ of that moment is optimal. Moment bounds for $V/n-\sigma^2$ of the expected order $n^{-p/2}$ would thus improve $\frac16$ to any exponent below $\frac14$. Going further needs more specific information about the martingale. We expect the rate $n^{-1/2+o(1)}$ for $N$ as well.

\paragraph{The process.} Theorem~\ref{thm:joint} gives the finite-dimensional distributions of $Y_n(\alpha)=(N_{\lfloor\alpha n\rfloor}-c_{\lfloor\alpha n\rfloor})/\sqrt n$. We expect $Y_n$ to converge in $D[0,1]$ to the Gaussian process with covariance $K$. For the bias this needs $\E\max_{m\le n}B_m^2=o(n)$. If Lemma~\ref{lem:keyrate} holds for $B_m$ uniformly in $m\le n$, which we expect from the proof in Section~\ref{sec:prefix}, this follows from a union bound over a grid of spacing $n^{1/3}$, since $|B_{m+1}-B_m|\le2$. It would then remain to prove tightness of the martingale part, for which maximal inequalities for martingales with bounded increments are available.

\paragraph{Higher moments.} Together with~\cite[Theorem~3]{B}, Theorem~\ref{thm:clt} implies that $(N-\E N)^2/n$ is uniformly integrable, but it says nothing about moments of order three and higher. Their convergence to the Gaussian moments would need cancellations like that of~\cite[Theorem~3]{B} at every order.

\appendix

\section{Proofs of Lemmas~\ref{lem:event}, \ref{lem:left} and~\ref{lem:OP}}\label{app:config}

Throughout this appendix $2\le k<J\le n$ and $L\ge2$ are as in Section~\ref{sec:config}, $(A_1,A_2)$ is a configuration with $A_1\subseteq[1,k-1]$ and $A_2\ne\emptyset$, and
\[
U=A_1\cup A_2,\qquad u=|U|,\qquad\mathcal K=U\cup\{k-1,k,J-1,J\}=\{t_0<\dots<t_a\},
\]
so that $a+1\le u+4$. We write $F_t=S_t-S_{t_0}$ for $t\in\mathcal K$ (the \emph{profile}), so that $F_{t_0}=0$ and $F_{t_l}=y_1+\dots+y_l$, where $y_l$ is the sum of the atom $\{t_{l-1}+1,\dots,t_l\}$. The map $y\mapsto(F_{t_1},\dots,F_{t_a})$ is a bijection of $G^a$, with inverse $y_l=F_{t_l}-F_{t_{l-1}}$.

\subsection{Proof of Lemma~\ref{lem:event}}
Both events are systems of homogeneous linear equations among the partial sums at the times of $\mathcal K$: $E_1$ is $S_s=S_k$ ($s\in A_1$) and $S_s=S_t$ ($s,t\in A_2$); $E_2$ is $S_s=S_{k-1}+(S_J-S_{J-1})$ ($s\in A_1$) and $S_s=S_t$ ($s,t\in A_2$), since $x_J=S_J-S_{J-1}$. Each equation has coefficients summing to $0$, so it is unchanged when every $S_t$ is replaced by $S_t-S_{t_0}=F_t$. Hence $E_i=\{y\in H_i\}$, where $H_i$ is the set of $y\in G^a$ whose profile satisfies the same equations. A set of solutions of homogeneous linear equations is a subgroup.\qed

\subsection{Ranks: proof of Lemma~\ref{lem:left}(a)}

\begin{lemma}\label{lem:rep}
Let $H\subseteq G^a$ and let $\mathrm{Rep}\subseteq\mathcal K\setminus\{t_0\}$. If every $y\in H$ is determined by the values $F_t$, $t\in\mathrm{Rep}$, of its profile, then $|H|\le n^{|\mathrm{Rep}|}$.
\end{lemma}

\begin{proof}
$y$ is determined by its profile, and the profile of $y\in H$ by its restriction to $\mathrm{Rep}$.
\end{proof}

For $H_1$, the equations put $A_1\cup\{k\}$ in one class of equal profile values and $A_2$ in another; the two classes merge exactly when $A_1\cap A_2\ne\emptyset$ or $k\in A_2$. Every other time of $\mathcal K$ is a class by itself. Take one representative in each class except the class of $t_0$, where $F=0$. If the classes merge, the number of classes is $(a+1)-|U\cup\{k\}|+1$, otherwise it is one more. Hence $|H_1|\le n^{a-\mathrm{rk}_1}$ with
\[
\mathrm{rk}_1=u-1+\one\bigl[A_1\cap A_2\ne\emptyset,\ k\notin A_2\bigr].
\]
Indeed, if $k\in A_2$ then $k\in U$ and the classes merge, giving $a-(u-1)$; if $A_1\cap A_2\ne\emptyset$ and $k\notin A_2$, then $k\notin U$ and the classes merge, giving $a-u$; otherwise $k\notin U$ and they do not, giving $a-(u-1)$.

For $H_2$, the equations put $A_1$ in one class, with common value $c=F_{k-1}+F_J-F_{J-1}$, and $A_2$ in another, merged exactly when $A_1\cap A_2\ne\emptyset$. Suppose $A_1\ne\emptyset$ and there is a pivot $z\in\{k-1,J-1,J\}\setminus U$, $z\ne t_0$. The equation for $c$ determines $F_z$ from the other two of $F_{k-1},F_{J-1},F_J$ and the value on $A_1$, so $z$ needs no representative. The same count gives $|H_2|\le n^{a-\mathrm{rk}_2}$ with
\[
\mathrm{rk}_2=u-1+\one\bigl[A_1\cap A_2\ne\emptyset\bigr].
\]
Without a pivot we still have the two classes $A_1$ and $A_2$, which gives $|H_2|\le n^{a-(u-2)}$. The bound with $\mathrm{rk}_2$ can then fail: for $A_1=\{k-1\}$ and $A_2=\{J-1,J\}$ we have $u=3$ and $\mathrm{rk}_2=2$, but the only equation of $H_2$ is $F_J=F_{J-1}$, so $|H_2|=n^{a-1}$. If $A_1=\emptyset$, then $H_2=H_1$.

Comparing, $\mathrm{rk}_1=\mathrm{rk}_2$ unless $A_1\cap A_2\ne\emptyset$ and $k\in A_2$, that is, unless $(A_1,A_2)\in\mathcal O$. There $\mathrm{rk}_1=u-1<u=\mathrm{rk}_2$. This proves Lemma~\ref{lem:left}(a). (The formal versions are \texttt{card\_H1set\_sharp} and \texttt{card\_H2set\_sharp}; the bound without a pivot is \texttt{card\_twoblock\_sharp}.)

Combined with Lemma~\ref{lem:block}(b), whose hypotheses hold when $L'\ge6(a+1)\log(n+1)$ and $4(a+1)(L'+1)\le n$, and with $2^{a+1}\le16\cdot2^u$, this gives
\begin{equation}\label{eq:rankbound}
\Pr(E_1)\le16\cdot2^un^{-\mathrm{rk}_1},\qquad\Pr(E_2)\le16\cdot2^un^{-\mathrm{rk}_2}\ \text{(with a pivot)},\qquad\Pr(E_2)\le16\cdot2^un^{2-u}\ \text{(always)}.
\end{equation}

\subsection{Classification of the leftover configurations}

Let $L+2\le k$ and $k+L+1\le J$, as in Lemma~\ref{lem:left}. Define the sets of times
\[
R_2=[k,k+L)\cup[J,J+L),\quad R_{\mathrm{top}}=(n-L,n],\quad R_{\mathrm{bot}}=[1,L],\quad R_1=[k-L-1,k-1],
\]
and call two times $s\ne c$ \emph{close} if $|s-c|<L$. Recall that the free class consists of the positions $\le t_0$ and $>t_a$.

\begin{lemma}\label{lem:classify}
Let $(A_1,A_2)\notin\mathcal O$ with $A_2\ne\emptyset$, and suppose that it is not the case that the free class has at least $L$ elements and (M1) or (M2) holds. Then $U$ contains one of the following patterns:
\begin{enumerate}[label=(P\arabic*),nosep]
\item a point of $R_2\cup R_{\mathrm{top}}\cup R_{\mathrm{bot}}$, and $A_1\cap A_2\ne\emptyset$;
\item a pair $\{s,r\}$ with $s\in R_1$, $r\in R_2$; or a pair $\{x,y\}$ with $x\in R_{\mathrm{bot}}$, $y\in R_{\mathrm{top}}$; or a close pair $\{s,c\}$ with $c\in R_2$;
\item a triple $\{s,c,r\}$ of distinct times with $s,c$ close and $r\in R_2$;
\item a point of $R_{\mathrm{bot}}$, and $J>n-L$.
\end{enumerate}
\end{lemma}

\begin{proof}
\emph{The free class is small.} Then $t_0<L$ and $t_a>n-L$. Since $k-1\ge L+1$, the times $k-1,k,J-1,J$ are at least $L+1$, so $t_0\in U\cap R_{\mathrm{bot}}$. Either $t_a\in U\cap R_{\mathrm{top}}$, which gives (P1) or the second pair in (P2), or $t_a=J>n-L$, which gives (P1) or (P4).

\emph{The free class is large and $A_1\cap A_2\ne\emptyset$.} Since $(A_1,A_2)\notin\mathcal O$, $k\notin A_2$. As (M2) fails, $J\in A_2$, or the atom beginning right after $k$ or after $J$ is small. In the first case $J\in U\cap R_2$. In the second, the cut point $t$ following $k$ (or $J$) satisfies $t-k<L$ (or $t-J<L$). It is not $J-1$ or $J$, because $J-1\ge k+L$, so $t\in U\cap R_2$. This is (P1).

\emph{The free class is large and $A_1\cap A_2=\emptyset$.} First, $U$ meets $R_2$: as above, (M2) fails, so $k\in A_2$, $J\in A_2$, or the cut point following $k$ or $J$ lies in $U\cap R_2$; fix $r\in U\cap R_2$. Next, (M1) fails, so some small atom has exactly one endpoint $s$ in $A_1$; let $c$ be its other endpoint, so $s,c$ are close and $c\in\mathcal K\setminus A_1=A_2\cup\{k-1,k,J-1,J\}$. Since $s<k$ and $J-1\ge k+L$, $c\notin\{J-1,J\}$. If $c\in\{k-1,k\}$, then $s\in R_1$, and $\{s,r\}$ is the first pair of (P2) ($s\ne r$ because $s<k\le r$). If $c\in A_2$, then $c\in U$; if $r=c$ we have the close pair $\{s,c\}$ with $c\in R_2$, and otherwise $\{s,c,r\}$ is the triple of (P3).
\end{proof}

\subsection{The function \texorpdfstring{$\mathcal G$}{G} and Lemma~\ref{lem:left}(b)}

For a set of times $U$ with $u=|U|$, put
\[
\begin{aligned}
\mathcal G(U)=2^u\Bigl(&\frac{64}{n^u}\,\one_{\mathrm{P1}}(U)+\frac{64\,n}{n^u}\bigl(\one_{\mathrm{P2}}(U)+\one_{\mathrm{P3}}(U)+\one[J>n-L]\,\one_{\mathrm{P4}}(U)\bigr)\\&+\frac{32\,n^2}{n^u}\,\one\bigl[\{k-1,J-1,J\}\subseteq U\bigr]\Bigr),
\end{aligned}
\]
where $\one_{\mathrm{P}i}(U)$ indicates that $U$ contains a pattern of type (P$i$), ignoring the side conditions on $A_1\cap A_2$. (This is \texttt{Gleft} in the formal proof.)

\begin{proof}[Proof of Lemma~\ref{lem:left}(b)]
Let $(A_1,A_2)$ be as in Lemma~\ref{lem:classify}. We bound $|\Pr(E_1)-\Pr(E_2)|\le\Pr(E_1)+\Pr(E_2)$ using~\eqref{eq:rankbound}.

$\Pr(E_1)$: if $A_1\cap A_2\ne\emptyset$, then $k\notin A_2$, so $\mathrm{rk}_1=u$ and (P1) holds; if $A_1\cap A_2=\emptyset$, then $\mathrm{rk}_1=u-1$ and one of (P2)--(P4) holds. In both cases $\Pr(E_1)\le\frac14\mathcal G(U)$, where for (P4) we use that Lemma~\ref{lem:classify} produces it only when $J>n-L$.

$\Pr(E_2)$: if $A_1=\emptyset$, then $E_2=E_1$. If there is a pivot, $\mathrm{rk}_2=\mathrm{rk}_1$ and the same bound holds. If there is no pivot, each of $k-1,J-1,J$ lies in $U$ or equals $t_0$. The times $J-1,J$ exceed $k-1\ge t_0$; and if $k-1=t_0\notin U$, then $A_1\subseteq[t_0,k-1]=\{k-1\}$, which contradicts $k-1\notin U$ and $A_1\ne\emptyset$. Hence $\{k-1,J-1,J\}\subseteq U$, and $\Pr(E_2)\le16\cdot2^un^{2-u}\le\frac12\mathcal G(U)$.

So $|\Pr(E_1)-\Pr(E_2)|\le\mathcal G(U)$. For the sum, note that a set $U$ of size $u$ containing a fixed set of $\nu$ times can be chosen in at most $\binom n{u-\nu}\le n^{u-\nu}/(u-\nu)!$ ways, so for $\gamma\ge0$
\begin{equation}\label{eq:patternsum}
\sum_{u\ge\nu}\binom n{u-\nu}8^un^{\gamma-u}\le8^\nu n^{\gamma-\nu}\sum_{i\ge0}\frac{8^i}{i!}=8^\nu e^8n^{\gamma-\nu}.
\end{equation}
Each union $U$ arises from at most $4^u$ pairs $(A_1,A_2)$, which produces the factor $4^u$ in front of $\mathcal G(U)$; together with the factor $2^u$ in $\mathcal G$ this is the $8^u$ of~\eqref{eq:patternsum}. The numbers of patterns are: at most $|R_2|+|R_{\mathrm{top}}|+|R_{\mathrm{bot}}|\le4L$ points for (P1); at most $(L+1)\cdot2L+L^2+2L\cdot2L\le8L^2+2L$ pairs for (P2); at most $n\cdot2L\cdot2L=4L^2n$ triples for (P3); at most $L$ points for (P4); and one triple for the last term. By~\eqref{eq:patternsum} with $(\nu,\gamma)=(1,0),(2,1),(3,1),(1,1),(3,2)$,
\[
\begin{aligned}
\sum_{|U|\le R}4^{|U|}\mathcal G(U)&\le\frac{64\cdot4L\cdot8e^8}n+\frac{64(8L^2+2L)\cdot64e^8}n+\frac{64\cdot4L^2\cdot512e^8}n\\&\qquad+\frac{32\cdot512e^8}n+\one[J>n-L]\,64L\cdot8e^8,
\end{aligned}
\]
which is at most $2^{20}e^8(L^2+1)/n+\one[J>n-L]\,2^{10}e^8L$. This is the claim, with the constants $2^{20}e^8$ and $2^{10}e^8$ in the two places.
\end{proof}

\subsection{The Bonferroni remainder: Lemma~\ref{lem:left}(c)}

\begin{proof}
For a configuration with $|U|=u$, the two remainder weights are the indicators of $E_1'=\{S_s=S_k\ (s\in A_1),\ S\text{ constant on }A_2\}$ and of the corresponding event for $\tau\omega$, which by the event form equals $E_2'=\{S_s=S_{k-1}+x_J\ (s\in A_1),\ S\text{ constant on }A_2\}$ in law (the weight for $A_2=\emptyset$ is bounded in the same way with the factor $n$). The profile argument above, with no pivot, gives $\Pr(E_1')\le2^{u+1}n^{2-u}$ and $\Pr(E_2')\le2^{u+4}n^{3-u}$, so both weights together have expectation at most $B(u)=2^{u+6}n^{3-u}$. Group the configurations of size $|A_1|+|A_2|=a$ by $u_1=|A_1|$, $u_2=|A_2|$ and the overlap $u_{12}=|A_1\cap A_2|$, so $u=u_1+u_2-u_{12}$. There are at most $\binom{k-1}{u_1}\binom{u_1}{u_{12}}\binom n{u_2-u_{12}}$ of them, and
\[
\binom{k-1}{u_1}\binom{u_1}{u_{12}}\binom n{u_2-u_{12}}B(u)\le\frac{n^{u_1}}{u_1!}\,2^{u_1}\,\frac{n^{u_2-u_{12}}}{(u_2-u_{12})!}\,2^{u+6}n^{3-u}\le64n^3\,\frac{8^u}{u!},
\]
using $u!\le2^u\,u_1!\,(u_2-u_{12})!$. Since $u\ge\max(u_1,u_2)\ge\lceil a/2\rceil\ge\lfloor(a+1)/2\rfloor\ge7$ and $8^u/u!$ is decreasing for $u\ge7$, each term is at most $64n^3\,8^{u_0}/u_0!$ with $u_0=\lfloor(a+1)/2\rfloor$. There are at most $(a+1)^2$ triples $(u_1,u_2,u_{12})$. The hypotheses $L'\ge6(a+6)\log(n+1)$ and $4(a+6)(L'+1)\le n$ cover Lemma~\ref{lem:block}(b) for all cut sets of size at most $u+5\le a+6$.
\end{proof}

\subsection{Proof of Lemma~\ref{lem:OP}}

\begin{proof}
For $(A_1,A_2)\in\mathcal O$ the union $U=A_1\cup A_2$ contains $k$ and has $u\ge2$ elements. Call $U$ \emph{spread} if all its gaps, and its first time, are at least $L$. If $U$ is spread, then $|\Pc(U)-n^{1-u}|\le(n+1)^ue^{-L/2}$: this is~\cite[Lemma~1]{B} with $W=G$, $s=0$ applied to the $u-1$ atoms between consecutive points of $U$, all of size at least $L$, as in~\cite[Section~5]{B}. If $U$ is not spread, then either a point of $U$ is close to $k$ or lies in $[1,L]$ (a pair $\{k,x\}$; at most $3L$ choices of $x$), or two points of $U$ other than $k$ are close (a triple $\{k,x,x'\}$; at most $2Ln$ choices); here we use $k\ge L+1$. For such $U$ we use $\Pc(U)\le2^un^{1-u}$, from Lemma~\ref{lem:block}(b), together with the trivial $n^{1-u}\le2^un^{1-u}$, so $|\Pc(U)-n^{1-u}|\le2^{u+1}n^{1-u}$.

Each union arises from at most $4^u$ pairs. For spread unions, summing $4^u(n+1)^ue^{-L/2}$ over at most $\binom nu\le(n+1)^u$ sets of each size $u\le R$ gives at most $(R+1)\bigl(4(n+1)^2\bigr)^Re^{-L/2}$. For the others,~\eqref{eq:patternsum} with $(\nu,\gamma)=(2,1)$ and $(3,1)$ gives at most
\[
2\Bigl(\frac{3L\cdot64e^8}n+\frac{2Ln\cdot512e^8}{n^2}\Bigr)\le\frac{2^{12}e^8L}n.
\]
Finally, by Lemma~\ref{lem:oid} with $x=1/n$, $-w_k(p_1-p_2)=n\sum_{\mathcal O}(-1)^{|A_1|+|A_2|}n^{-|A_1\cup A_2|}$, the sum over all of $\mathcal O$. The configurations with $|A_1|+|A_2|>R$ have $u\ge\lfloor R/2\rfloor+1$, so their total is at most $\sum_{U\ni k,\ u\ge\lfloor R/2\rfloor+1}4^un^{1-u}\le(n+1)\,4^{\lfloor R/2\rfloor+1}/\lfloor R/2\rfloor!$, by the same counting. The three bounds sum to $\mathrm{oErr}(n,R,L)$, with $C=2^{12}e^8$.
\end{proof}

\section{Proofs of Propositions~\ref{prop:prefixmv} and~\ref{prop:keyP}}\label{app:prefix}

Throughout, $2\le m\le n$, $q=1-\frac1n$, $\eta=(t_2-1)/(n-1)$, and for $g\in G$ let $H^{(m)}_g=\#\{k\le m:S_k=g\}$, so that $N_m=\#\{g:H_g^{(m)}\ge1\}$ and $Z_m=n-N_m=\#\{g:H^{(m)}_g=0\}$. The proofs of~\cite[Theorems~2 and~3]{B} are organized in Steps~1--5 and~0--6, and we refer to them by these numbers. The key observation is that the ordering is still a uniformly random ordering of all of $G$; only the set of times is restricted to $[1,m]$. So every estimate of~\cite{B} that concerns a single set of times $K$ applies to $K\subseteq[1,m]$ unchanged, and every error bound that is a sum of nonnegative terms over sets $K\subseteq[1,n]$ bounds the corresponding sum over $K\subseteq[1,m]$.

\subsection{The mean}
The identity of~\cite[Section~2]{B} applied to $H_g^{(m)}$ gives, for every $R\ge1$,
\[
\Bigl|\E N_m-\sum_{r=1}^R(-1)^{r-1}C_r^{(m)}\Bigr|\le C^{(m)}_{R+1},\qquad C_r^{(m)}=\sum_{K\subseteq[1,m],\,|K|=r}P(\ell(K)),
\]
where $P(\ell(K))$ is the block probability of~\cite[Section~2]{B} for the times $K$: its blocks are the positions between consecutive times of $K$, and its free class consists of all other positions, including those after $m$. Steps~1--3 of~\cite[Theorem~2]{B} estimate $P(\ell(K))$ for a single $K$ and therefore hold verbatim. In Step~4, the number of internal gaps of size~$2$ among the $r$-subsets of $[1,m]$ is exactly $(m-2)\binom{m-3}{r-2}$: a gap $\{s,s+2\}$ with $s+2\le m$ can be chosen in $m-2$ ways, and the remaining $r-2$ times avoid $s+1$ and are otherwise arbitrary in $[1,m]\setminus\{s,s+1,s+2\}$, giving $\binom{m-3}{r-2}$. The error terms of Step~4 are sums of nonnegative quantities over $K$, and are bounded by the same sums over $K\subseteq[1,n]$. Hence, with $L_r$ as in Step~1 and under its hypothesis $3r^2(L_r+1)\le n$,
\[
\Bigl|C^{(m)}_r-\binom mr n^{1-r}+\eta\,(m-2)\binom{m-3}{r-2}n^{1-r}\Bigr|\le\frac{1+(r+1)^3L_r^2/(r-2)!}{n}\qquad(r\ge2),
\]
and $C_1^{(m)}=m$. The two main terms are summed exactly:
\[
\begin{gathered}
\sum_{r\ge1}(-1)^{r-1}\binom mrn^{1-r}=n\bigl(1-q^m\bigr)=c_m,\\
\sum_{r\ge2}(-1)^{r-1}\Bigl(-\eta(m-2)\binom{m-3}{r-2}n^{1-r}\Bigr)=\eta\,\frac{m-2}n\,q^{m-3},
\end{gathered}
\]
the second by the binomial theorem after the substitution $i=r-2$. As in Step~5, take $R=2\lfloor\log_2n\rfloor+2$ and $n\ge2^{40}$. Then the errors sum to $O(\log^2(n+1)/n)$, and the tails $\sum_{r>R}\binom mrn^{1-r}\le n\sum_{r>R}1/r!$ and the remainder $C^{(m)}_{R+1}$ are $O(1/n)$, since $\binom mr\le n^r/r!$ and $n^2\le(R+1)!$. Small $n$ are absorbed into the constant. This proves the first estimate. (The formal versions are \texttt{CrP\_second}, \texttt{sum\_gap\_twoP}, \texttt{occ\_eq\_sumP}, \texttt{alt\_binom} and \texttt{Prefix.second\_orderP\_thm}.)

\subsection{The variance}
Step~0 of~\cite[Theorem~3]{B} applies to $Z_m$ with $F^{(m)}_{a,c}=\sum_{g\ne g'}\E\binom{H_g^{(m)}}a\binom{H^{(m)}_{g'}}c$: the two-variable Bonferroni bound is pointwise in $H_g^{(m)},H_{g'}^{(m)}$, and $F_{0,c}^{(m)}=(n-1)C_c^{(m)}$. Steps~1 and~2 concern a single coloured set $(K,A)$ and hold verbatim for $K\subseteq[1,m]$. In Step~3 the sum over $K\subseteq[1,m]$ with $|K|=q'=a+c$ has main term $(n-1)\binom m{q'}\binom{q'}a n^{1-q'}$ and size-$2$ term
\[
-(t_2-1)\Bigl(\binom{q'}a-2\binom{q'-2}{a-1}\Bigr)(m-2)\binom{m-3}{q'-2}n^{1-q'},
\]
by the gap count above, while the error is bounded by the same sum over $K\subseteq[1,n]$. Write $d_{a,c}$ for this size-$2$ term divided by $-(t_2-1)$. Since $\binom{q'}a-2\binom{q'-2}{a-1}=\binom{q'-2}a+\binom{q'-2}{a-2}$, this is the $d_{a,c}$ of the outline in Section~\ref{sec:prefix}.

Step~4 is replaced by exact computations. Over a square $[0,N_0]^2$ with $N_0\ge m$,
\[
\sum_{a,c\le N_0}(-1)^{a+c}\binom m{a+c}\binom{a+c}an^{-a-c}=\Bigl(1-\frac2n\Bigr)^m,
\]
because the terms with $a+c>m$ vanish and $\sum_{a+c=s}\binom sa=2^s$. Similarly, putting $s=a+c-2$ and using $\sum_a\binom sa=\sum_a\binom s{a-2}=2^s$,
\[
\sum_{a,c\le N_0}(-1)^{a+c}\Bigl[\binom{a+c-2}a+\binom{a+c-2}{a-2}\Bigr](m-2)\binom{m-3}{a+c-2}n^{1-a-c}=2\,\frac{m-2}n\Bigl(1-\frac2n\Bigr)^{m-3}.
\]
The entries of both double sums with $a+c=s$ are at most $n^2\,2^s/s!$ in absolute value, so truncating them to $[0,R]^2$ with $R=2\lfloor\log_2n\rfloor+2$ costs $O(1)$; the edges $a=0$ or $c=0$ are handled by the mean, as in~\cite{B}. The error terms of Step~4 and the Bonferroni remainders of Step~0 are sums of the same nonnegative bounds as in~\cite{B} over a subset of the configurations, so they are $O(\log^2(n+1))$. Hence
\[
\E Z_m(Z_m-1)=n(n-1)\Bigl(1-\frac2n\Bigr)^m-2(t_2-1)\frac{m-2}n\Bigl(1-\frac2n\Bigr)^{m-3}+O(\log^2n).
\]
For Step~5, the first estimate gives $\E Z_m=nq^m-\eta\frac{m-2}nq^{m-3}+\varepsilon$ with $|\varepsilon|=O(\log^2(n+1)/n)$, and $|\E Z_m-nq^m|\le2$. Inserting these into $\Var N_m=\E Z_m(Z_m-1)+\E Z_m-(\E Z_m)^2$ and using $t_2-1=\eta(n-1)$,
\[
\Var N_m-V_{\mathrm{occ}}(n,m)=2\eta\,\frac{m-2}n\Bigl(nq^{2m-3}-(n-1)\Bigl(1-\frac2n\Bigr)^{m-3}\Bigr)+O(\log^2n).
\]
The bracket is at most $3$ in absolute value for $n\ge4$ (\texttt{bracketP}): $q^2=(1-\frac2n)(1+\frac1{n(n-2)})$ gives $nq^{2m-3}=nq^{-3}(1-\frac2n)^m(1+\frac1{n(n-2)})^m$, and both terms are $n(1-\frac2n)^{m-3}+O(1)$. This proves the second estimate. (The formal versions are \texttt{EFP\_second}, \texttt{occ\_squareP}, \texttt{dPP\_full}, \texttt{EZZP\_expansion} and \texttt{Prefix.variance\_thmP}.)

\subsection{Proof of Proposition~\ref{prop:keyP}}
Let $X=[1,m]$. We go through Sections~\ref{sec:red}--\ref{sec:main} and list what changes.

\emph{Reduction.} Lemma~\ref{lem:EB2} holds for $N_m$, with the same proof, since $\E[\pi_k\iota_k]$ and the martingale identities of Lemma~\ref{lem:mart} do not involve $m$. Lemma~\ref{lem:theta}(a) gives $\Delta_m=-\sum_{k\le m}w_k^{(m)}\Theta^{(m)}_k$. The swap identity~(b) only uses that $Z_m$ is a function of the ordering and that $\pi_k$ is the average of $\xi_k\circ\tau_{kJ}$ over $J\ge k$, so $\E[Z_m\iota_k]=\frac1r\sum_{J>k}\Gamma^{(m)}_J$ with $\Gamma^{(m)}_J=\E[\xi_k(Z_m-Z_m\circ\tau_{kJ})]$. The crude bounds~(c),~(d) hold for $Z_m$: $\tau_{kJ}$ changes at most $J-k$ of the partial sums $S_1,\dots,S_m$, so $|Z_m-Z_m\circ\tau_{kJ}|\le J-k$; and $N_m-N_{k-1}\in[0,m-k+1]$ and $Z_m\le n$ give $|\Theta^{(m)}_k|\le r+1$ and $|\Theta_k^{(m)}|\le2n(k-1)/r+1$ as before.

\emph{Configuration expansion.} Replace $h_2(g)$ in Section~\ref{sec:config} by $h_2^{(m)}(g)=\#\{t\in X:S_t(\rho_2)=g\}$. Then $\xi_k(\rho_1)Z_m(\rho_2)=\sum_g\one[h_1+h_2^{(m)}(g)=0]$, and Lemma~\ref{lem:expand} holds with configurations $(A_1,A_2)$, $A_2\subseteq X$, and $C_a$ replaced by the corresponding sum $C^X_a\le C_a$ over $A_2\subseteq X$. A configuration with $A_2\subseteq X$ is a configuration of Section~\ref{sec:config}, so the event form, Lemmas~\ref{lem:event}--\ref{lem:O} and the bound $|\Pr(E_1)-\Pr(E_2)|\le\mathcal G(A_1\cup A_2)$ of Lemma~\ref{lem:left}(b) apply to it unchanged. All error terms in Proposition~\ref{prop:gamma} are sums over configurations of nonnegative bounds (good configurations, $\mathcal G$, and the Bonferroni remainder $\E[C^X_{R+1}(\omega,\omega)+C^X_{R+1}(\omega,\tau\omega)]$), and restricting to $A_2\subseteq X$ can only decrease them. Hence, under the hypotheses of Proposition~\ref{prop:gamma},
\[
|\Gamma^{(m)}_J-\mathrm{OP}^X_k|\le\mathrm{GErr}(n,R,L)+\one[J>n-L]\,CL,
\]
where $\mathrm{OP}^X_k$ is $\mathrm{OP}_k$ with $A_2\subseteq X$. (Formal: \texttt{cfgSumX\_le}, \texttt{Gamma\_approxX}.)

\emph{The class $\mathcal O$.} In the proof of Lemma~\ref{lem:OP} (Appendix~\ref{app:config}), the spread, non-spread and tail errors are again sums of nonnegative terms over unions, so they are at most $\mathrm{oErr}(n,R,L)$ for $A_2\subseteq X$ as well. The main term is computed exactly as in Lemma~\ref{lem:oid}, now with time $t\in X$, $t>k$, in $A_2$ or not (weights $-x$ and $1$), and times $t\notin X$ excluded; since $[1,k-1]\subseteq X$ for $k\le m$, the result is
\[
\sum_{\substack{A_1\subseteq[1,k-1],\ A_2\subseteq X\\k\in A_2,\ A_1\cap A_2\ne\emptyset}}(-1)^{|A_1|+|A_2|}x^{|A_1\cup A_2|}=-x(1-x)^{|X\cap(k,n]|}\bigl((1-x)^{k-1}-(1-2x)^{k-1}\bigr).
\]
With $|X\cap(k,n]|=m-k$ and $x=1/n$, $n$ times the right side is $-q^{m-k}(p_1-p_2)=-w^{(m)}_k(p_1-p_2)$. So $|\mathrm{OP}^X_k+w^{(m)}_k(p_1-p_2)|\le\mathrm{oErr}(n,R,L)$. (Formal: \texttt{oSumX\_eq}, \texttt{OP\_approxX}.)

\emph{Assembly.} Lemma~\ref{lem:mid} holds for $\Theta^{(m)}_k$, $k\le m$, with the same bound: its proof combines $\E[Z_m\iota_k]=\frac1r\sum_{J>k}\Gamma^{(m)}_J$, the two previous paragraphs, and $w^{(m)}_k\E[\pi_k(1-\pi_k)]=w_k^{(m)}(1-\frac1r)(p_1-p_2)$ up to $2e_1+e_2$ (Lemma~\ref{lem:moments}, which does not involve $m$), and the main terms cancel because both carry the factor $w_k^{(m)}$. (Formal: \texttt{ThetaP\_mid}.) The splitting of $\sum_{k\le m}|\Theta_k^{(m)}|$ in the proof of Proposition~\ref{prop:key} uses only Lemma~\ref{lem:mid} and the crude bounds, all of which hold with the same constants; and $w_k^{(m)}\le1$. So
\[
|\Delta_m|\le(L+1)(4L+1)+T(T+1)+n\bigl(\mathrm{GErr}+\mathrm{oErr}+2e_1+e_2\bigr)+n\,\frac{(L+1)(L+1+\mathrm{oErr})+CL^2+1}T,
\]
which is the bound of Proposition~\ref{prop:key} (formal: \texttt{keyErr\_paramP}, identical in form to \texttt{keyErr\_param}). With the parameters chosen there, it is $o(n)$ uniformly in $m\le n$.\qed

\section{Formal statements in Lean}\label{app:lean}

The table lists, for each statement of the paper, the corresponding Lean results. All names except those in the namespaces \texttt{MartingaleCLT}, \texttt{Esseen} and \path{LevConjecture.Prefix} (written \texttt{Prefix.}) are in the namespace \path{LevConjecture.CLT}. 

\begin{center}\footnotesize\renewcommand{\arraystretch}{0.94}
\begin{tabular}{@{}>{\raggedright\arraybackslash}p{4.0cm}>{\raggedright\arraybackslash}p{6.6cm}>{\raggedright\arraybackslash}p{4.0cm}@{}}
\toprule
Paper statement & Lean result & Note\\
\midrule
Theorem~\ref{thm:clt} & \texttt{clt}, \texttt{clt\_of\_key} & \texttt{clt := clt\_of\_key key\_hyp}\\
Corollary~\ref{cor:unif} & \texttt{clt\_uniform}, \texttt{clt\_uniform\_seq}, \texttt{std\_cdf\_tendsto}, \texttt{polya} & P\'olya's theorem is \texttt{polya}\\
Corollary~\ref{cor:rate} & \texttt{clt\_kolmogorov}, \texttt{clt\_kolmogorov\_std}, \texttt{kolmogorov\_core}, \texttt{Esseen.smoothing\_ineq}, \texttt{.smoothed\_diff\_le}, \texttt{.conv\_fourier}, \texttt{.kolmogorov\_of\_charFun} & \eqref{eq:smoothing} is \texttt{Esseen.smoothing\_ineq}\\
Proposition~\ref{prop:mclt} & \texttt{MartingaleCLT.norm\_local}, \texttt{.charFun\_bound}, \texttt{.tendstoInDistribution\_sum} & Standalone library\\
Lemma~\ref{lem:dec} & \texttt{decomposition} & Pointwise identity\\
Lemma~\ref{lem:mart} & \texttt{martingale\_orth}, \texttt{piK\_eq\_avg\_swap}, \texttt{sum\_piK\_mul}, \texttt{sum\_Mpart}, \texttt{sum\_Mpart\_sq} & \\
Lemma~\ref{lem:block} & \texttt{prob\_atoms}, \texttt{prob\_atoms\_gen}, \texttt{cond\_pred}, \texttt{prob\_atoms\_crude} & (a) with $S=\emptyset$ is \texttt{prob\_atoms}\\
Lemma~\ref{lem:ghost} & \texttt{prob\_cfg\_good}, \texttt{prob\_cfg\_le}, \texttt{avoid\_explicit}, \texttt{ghost\_prob} & \\
Lemma~\ref{lem:moments} & \texttt{mean\_piK}, \texttt{mean\_piK\_sq}, \texttt{mean\_piK\_dev} & \\
Proposition~\ref{prop:M} & \texttt{tendsto\_sig2n}, \texttt{mean\_abs\_Vc}, \texttt{mean\_abs\_Q\_sub\_V}, \texttt{hQ\_uniform}, \texttt{martingale\_part\_clt} & \\
Lemma~\ref{lem:EB2} & \texttt{sum\_B\_sq}, \texttt{mean\_B\_sq} & \\
Proposition~\ref{prop:key} & \texttt{key\_hyp}, \texttt{keyErr\_param} & $\Delta$ is \texttt{keyErr}\\
Proof of Theorem~\ref{thm:clt} & \texttt{mean\_B\_sq\_small}, \texttt{clt\_of\_key} & Uses \texttt{variance\_thm}, \texttt{main\_theorem} of~\cite{B}\\
Lemma~\ref{lem:theta} & \texttt{keyErr\_eq}, \texttt{abs\_keyErr\_le}, \texttt{sum\_Z\_inc\_swap}, \texttt{Gamma\_near}, \texttt{abs\_mean\_N\_inc\_le}, \texttt{Theta\_tail}, \texttt{Theta\_small} & \\
Lemma~\ref{lem:expand} & \texttt{pointwise\_cfg}, \texttt{Gamma\_expand} & \\
Lemma~\ref{lem:event} & \texttt{strad\_term\_eq} & \\
Lemma~\ref{lem:good} & \texttt{card\_fib\_M1}, \texttt{card\_fib\_M2}, \texttt{Esm\_swap}, \texttt{good\_diff} & \\
Lemma~\ref{lem:O} & \texttt{WtG\_O\_zero}, \texttt{dO\_eq} & \\
Lemma~\ref{lem:left} & \texttt{card\_H1set\_sharp}, \texttt{card\_H2set\_sharp}, \texttt{leftover\_le}, \texttt{leftover\_total}, \texttt{trunc\_bound} & $\mathcal G$ is \texttt{Gleft}\\
Proposition~\ref{prop:gamma} & \texttt{Gamma\_approx} & \texttt{GErr}, \texttt{GEnd}\\
Lemma~\ref{lem:oid} & \texttt{oSum\_eq} & \\
Lemma~\ref{lem:OP} & \texttt{OP\_approx} & \texttt{oErr}\\
Lemma~\ref{lem:mid} & \texttt{Theta\_mid} & \\
\midrule
Theorem~\ref{thm:rate} & \texttt{clt\_rate} & For every $\varepsilon>0$\\
Proposition~\ref{prop:stopped} & \texttt{MartingaleCLT.charFun\_bound\_sharp}, \texttt{.charFun\_bound\_stopped} & Standalone library\\
Lemma~\ref{lem:quadrate} & \texttt{sig2n\_rate}, \texttt{mean\_abs\_Q\_sum}, \texttt{mean\_Vc\_ge}, \texttt{errG\_rate}, \texttt{quad\_rate} & $R=\lfloor c/K\rfloor$ is \texttt{Rg}\\
Lemma~\ref{lem:keyrate} & \texttt{keyErr\_param\_sum}, \texttt{keyErr\_rate}, \texttt{B\_rate} & \\
\midrule
Theorem~\ref{thm:prefix} & \texttt{clt\_prefix}, \texttt{clt\_prefix\_of\_key} & \texttt{:= clt\_prefix\_of\_key key\_hypP}\\
Theorem~\ref{thm:joint} & \texttt{clt\_joint}, \texttt{clt\_lincomb}, \texttt{martingale\_part\_cltJ} & Limit \texttt{multivariateGaussian}\\
Proposition~\ref{prop:prefixmv} & \texttt{Prefix.second\_orderP\_thm}, \texttt{Prefix.variance\_thmP}, \texttt{Prefix.EZZP\_expansion}, \texttt{Prefix.dPP\_full} & \\
Proposition~\ref{prop:keyP} & \texttt{key\_hypP}, \texttt{keyErr\_paramP}, \texttt{ThetaP\_mid}, \texttt{Gamma\_approxX}, \texttt{OP\_approxX}, \texttt{oSumX\_eq} & $X$ a set of times\\
Section~\ref{sec:prefix}, proofs & \texttt{decompositionP}, \texttt{sum\_MpartP\_sq}, \texttt{martingale\_part\_cltP}, \texttt{sig2nP\_eq}, \texttt{sigJ\_eq}, \texttt{Cn\_eq}, \texttt{tendsto\_Cn}, \texttt{Kfun\_eq}, \texttt{Vocc\_sig2nP}, \texttt{mean\_B\_sq\_smallP} & \\
\bottomrule
\end{tabular}
\end{center}

Two auxiliary lemmas of Appendix~\ref{app:config} are not listed in the table: they are \texttt{classify} (Lemma~\ref{lem:classify}) and \path{card_le_of_determined} (Lemma~\ref{lem:rep}). The proofs of the results listed for Lemma~\ref{lem:left} use them, so the axiom audit covers them as well.

\section*{Declarations}
\paragraph{Competing interests.} The author declares none.

\paragraph{Funding.} This research received no specific grant from any funding agency, commercial or not-for-profit sectors.

\paragraph{Data and code availability.} The Lean~4 formalization of all results is publicly available at \url{https://github.com/andreibrash/lev-conjecture} (release \texttt{clt-v1.2}) and as ancillary files of the arXiv version of this paper. The ancillary files also contain the simulation code of Section~\ref{sec:num}, with all random seeds.

\section*{Acknowledgments}
Claude (Anthropic; models Claude Opus~5.5 and Claude Opus~5.6), an AI system used through the Claude app (\url{https://claude.ai}) on 22--26 December 2026, assisted with developing the proofs, writing the Lean formalization, running the numerical experiments, and drafting, reviewing and revising the text. The author directed the work, checked the results, and takes full responsibility for the content.

\end{document}